\documentclass[12pt]{article}
\usepackage{amssymb,amsthm,amsmath,amsfonts,latexsym,tikz,hyperref,ytableau,authblk,mathdots,marvosym}
\usepackage[notref, notcite]{showkeys}
\usepackage[hmargin=1in,vmargin=1in]{geometry}

\newtheorem{thm}{Theorem}[section]
\newtheorem{prop}[thm]{Proposition}
\newtheorem{cor}[thm]{Corollary}
\newtheorem{lem}[thm]{Lemma}
\newtheorem{conj}[thm]{Conjecture}
\newtheorem{exa}[thm]{Example}
\newtheorem{question}[thm]{Question}
\newtheorem{defn}[thm]{Definition}

\DeclareMathOperator{\SL}{SL}

\DeclareMathOperator{\gm}{gm}
\DeclareMathOperator{\llm}{llm}
\DeclareMathOperator{\lex}{lex}

\newcommand{\bvb}{\ol{\bv}}

\newcommand{\fri}{\mathfrak{i}}

\newcommand{\sea}{\searrow}
\newcommand{\nea}{\nearrow}
\newcommand{\ssea}{\scriptscriptstyle\searrow}
\newcommand{\snea}{\scriptscriptstyle\nearrow}

\newcommand{\rmm}{\mathcal{M}}
\newcommand{\drm}{\mathcal{M}}

\newcommand{\tf}{T_\updownarrow}

\newcommand{\mupm}[1]{\begin{pmatrix}#1 &1\\0&1 \end{pmatrix}}
\newcommand{\mdom}[1]{\begin{pmatrix} 1+ #1 & -#1\\1&0 \end{pmatrix}}

\newcommand{\rnk}{\mathfrak{i}}
\newcommand{\bwt}{\tilde{\bw}}
\newcommand{\bct}{\tilde{\bc}}

\newcommand{\ben}{\begin{enumerate}}
\newcommand{\een}{\end{enumerate}}
\newcommand{\ble}{\begin{lem}}
\newcommand{\ele}{\end{lem}}
\newcommand{\bth}{\begin{thm}}
\renewcommand{\eth}{\end{thm}}
\newcommand{\bpr}{\begin{prop}}
\newcommand{\epr}{\end{prop}}
\newcommand{\bco}{\begin{cor}}
\newcommand{\eco}{\end{cor}}
\newcommand{\bcon}{\begin{conj}}
\newcommand{\econ}{\end{conj}}
\newcommand{\bde}{\begin{defn}}
\newcommand{\ede}{\end{defn}}
\newcommand{\bex}{\begin{exa}}
\newcommand{\eex}{\end{exa}}
\newcommand{\barr}{\begin{array}}
\newcommand{\earr}{\end{array}}
\newcommand{\btab}{\begin{tabular}}
\newcommand{\etab}{\end{tabular}}
\newcommand{\beq}{\begin{equation}}
\newcommand{\eeq}{\end{equation}}
\newcommand{\bea}{\begin{eqnarray*}}
\newcommand{\eea}{\end{eqnarray*}}
\newcommand{\bal}{\begin{align*}}
\newcommand{\bce}{\begin{center}}
\newcommand{\ece}{\end{center}}
\newcommand{\bpi}{\begin{picture}}
\newcommand{\epi}{\end{picture}}
\newcommand{\bpp}{\begin{picture}}
\newcommand{\epp}{\end{picture}}
\newcommand{\bfi}{\begin{figure} \begin{center}}
\newcommand{\efi}{\end{center} \end{figure}}
\newcommand{\bprf}{\begin{proof}}
\newcommand{\eprf}{\end{proof}\medskip}

\newcommand{\bsl}{\begin{slide}{}}
\newcommand{\esl}{\end{slide}}
\newcommand{\bfr}{\begin{frame}}
\newcommand{\efr}{\end{frame}}

\newcommand{\hqed}{\hfill \qed}

\newcommand{\eqed}[1]{$\textcolor{white}{\qed}\hfill{\dil#1}\hfill\qed$}
\newcommand{\eqqed}[1]{$\rule{1ex}{0ex}\hfill{\dil#1}\hfill\qed$}

\newcommand{\ol}{\overline}

\newcommand{\hs}[1]{\hspace{#1}}
\newcommand{\hso}[1]{\hspace{-1pt}}
\newcommand{\vs}[1]{\vspace{#1}}

\newcommand{\emp}{\emptyset}

\newcommand{\sbe}{\subseteq}

\newcommand{\setm}{\setminus}

\newcommand{\iso}{\cong}

\newcommand{\case}[4]{\left\{\barr{ll}#1&\mbox{#2}\\#3&\mbox{#4}\earr\right.}
\newcommand{\fl}[1]{\lfloor #1 \rfloor}

\def\<{\langle}
\def\>{\rangle}

\newcommand{\ra}{\rightarrow}

\newcommand{\al}{\alpha}
\newcommand{\be}{\beta}
\newcommand{\ga}{\gamma}
\newcommand{\de}{\delta}
\newcommand{\ep}{\epsilon}

\newcommand{\ka}{\kappa}
\newcommand{\la}{\lambda}

\newcommand{\si}{\sigma}

\newcommand{\0}{{\bf 0}}
\newcommand{\1}{{\bf 1}}

\newcommand{\bc}{{\bf c}}
\newcommand{\bd}{{\bf d}}

\newcommand{\br}{{\bf r}}
\newcommand{\bs}{{\bf s}}

\newcommand{\bu}{{\bf u}}
\newcommand{\bv}{{\bf v}}
\newcommand{\bw}{{\bf w}}

\newcommand{\bP}{{\bf P}}
\newcommand{\bQ}{{\bf Q}}

\newcommand{\bbN}{{\mathbb N}}

\newcommand{\bbQ}{{\mathbb Q}}

\newcommand{\bbZ}{{\mathbb Z}}

\newcommand{\cF}{{\cal F}}

\newcommand{\cM}{{\cal M}}

\newcommand{\cO}{{\cal O}}

\newcommand{\dil}{\displaystyle}

\definecolor{teal}{RGB}{27, 191, 209}
\definecolor{pea}{RGB}{92, 168, 30}
\definecolor{coral}{RGB}{241, 83, 30}

\begin{document}
\pagestyle{plain}

\title{A $q$-analogue of the grid Markov numbers and monotonicity results}
\author[1]{Ezgi Kantarc{\i} O\u{g}uz}
\author[2]{Bruce E. Sagan}
\affil[1]{Department of Mathematics, Galatasaray University, Istanbul, Turkey}
\affil[2]{Department of Mathematics, Michigan State University, East Lansing, MI 48824, USA}

\date{\today\\[10pt]
	\begin{flushleft}
	                                       \\[5pt]
	\end{flushleft}}

\maketitle

\begin{abstract}
A Markov triple is a positive solution  $(x,y,z)$ to the  Diophantine equation 
$x^2+y^2+z^2=3xyz$.  A positive integer $m$ is a Markov number if it is an element of some Markov triple, and such numbers can be indexed by reduced fractions $t/s$ between zero and one.  The famous Markov Conjecture states that every Markov number $m$ is the maximum of a unique Markov triple.  One way to make progress on this conjecture is to show that certain sequences of Markov numbers are strictly increasing or strictly decreasing.  In his book on Markov numbers, Aigner conjectured three such monotonicity results and various authors have proved them.  Lagisquet, Pelantov\'a, Tavenas, and  Vuillon generalized the notion of a Markov number to all pairs of indices $(s,t)$ such that $s\ge t\ge 0$ and proved an analogue of Aigner's former conjectures in this broader setting of what we call grid Markov numbers.  The purpose of this work is to define a $q$-analogue $\gm_q(s,t)$ of the Lagisquet et al.\ grid Markov numbers and show that they also satisfy corresponding monotonicity results for the component-wise partial order on polynomials.  We do this in two ways: by using certain $q$-analogues of matrices in $\SL(2,\bbZ)$ and by using the ideal generating function for fence posets.  We end with various comments and open questions.
\end{abstract}

\section{Introduction}

{\em Markov's Diophantine equation} was defined by A. Markov in the late 1800's~\cite{mar:fqb1,mar:fqb2}
$$
x^2 + y^2 + z^2 = 3xyz.
$$
Solutions consisting of positive numbers are called {\em Markov triples} and numbers that occur in triples are called {\em Markov numbers}, $m$. They are in correspondence with Markov and Lagrange spectras, describing the behaviour of binary quadratic forms and best rational approximations respectively. We let
$$
\cM = \{m \mid \text{$m$ is a Markov number}\}.
$$
The following famous conjecture was made by Frobenius~\cite{fro:gab}. 
\begin{conj}[Markov Conjecture 1]
\label{fro:con}
Every $m\in\cM$ is the maximum of exactly one Markov triple (up to reordering of the triple).
\end{conj}

All solutions can be obtained from the initial solution $(1,1,1)$ via Vieta jumps, giving solutions a binary tree structure, similar to that of the Farey tree. It is therefore possible to index maximums of Markov triples by rationals between $[0,1]$ with a surjective map $\bbQ_{[0,1]}\ra\cM$ where $t\mapsto m_t$.  The previous conjecture can be restated as follows.
\begin{conj}[Markov Conjecture 2]
The function $t\mapsto m_t$ is injective.
\end{conj}

This conjecture, celebrated in Aigner's book ``Markov's theorem and 100 years of the uniqueness conjecture"~\cite{aig:mt1} is still open today.
One way of making progress would be to identify sequences of Markov numbers which are strictly increasing or strictly deceasing.  Three such monotonicity conjectures were made in the book just mentioned.
\bcon[{\cite[Conjectures 10.11]{aig:mt1}}]
We have the following inequalities for positive integers $x,y,s,t$.
\ben
\item[(a)] (Fixed Numerator Conjecture)  If $y<s<t$ with $\gcd(y,s)=\gcd(y,t)=1$ then 
$$
m_{y/s} < m_{y/t}.
$$
\item[(b)] (Fixed Denominator Conjecture)  If $s<t<x$ with $\gcd(x,s)=\gcd(x,t)=1$ then 
$$
m_{s/x} < m_{t/x}.
$$
\item[(a)] (Fixed Sum Conjecture)  If $y>s$ with $\gcd(x,y)=\gcd(x+s,y-s)=1$ then 
$$
m_{y/x} < m_{(y-s)/(x+s)}.
$$
\een
\econ

The Fixed Numerator Conjecture was first proved by Rabideau and Schiffler~\cite{RS:cfo} using properties of continued fractions and snake graphs.  A simpler proof was given by Lagisquet. Pelantov\'a, Tavenas, and Vuillon~\cite{LPTV:mnf} using Theorem~\ref{m(c(p,q))} below, and they were also able to give demonstrations of the other two parts of  Aigner's  Conjecture. In fact, they extended Markov numbers and corresponding monotonicity results to numbers $m(x,y)$ for all integer pairs $(x,y)$ where $x\ge y\ge 0$ in such a way that when $\gcd(x,y)=1$ we recover the ordinary Markov number $m_{y/x}$. Their method was to associate with each North-East lattice path from $(0,0)$ to $(x,y)$ a product of matrices in $\SL(2,\bbZ)$. An equivalent construction was given in Lee, Li, Rabideau, and Schiffler~\cite{LLRS:omn} this time using cluster algebras as a tool to generalize to all pairs $(x,y)$. 
To differentiate them from other generalizations of Markov numbers, we use  the term {\em grid Markov numbers} to refer to the version extended to all $(x,y)$ .

In this work, we study a natural $q$-deformation $\gm_q(x,y)$ of grid Markov numbers obtained by replacing the matrices of Lagisquet et al.~\cite{LPTV:mnf} with  certain $q$-analogues. In the language of cluster algebras as used in  \cite{LLRS:omn}, this can be viewed as a specialization of the $F$-polynomial of the curves describing Markov numbers, multiplied by a power of $q$.
We prove that a $q$-version of the above monotonicity results hold where we partially order polynomials in $q$ component-wise.
We also prove that our the $q$-grid Markov numbers satisfy a version of the  uniqueness conjecture, extending the previous results of \cite{LLS:qmi}.
One of our main theorems is as follows.  In it and what follows,
$$
\bbN = \text{ the nonnegative integers}.
$$

\bth 
\label{q-grid:thm}
Suppose $(x,y)\in\bbN^2$.
\ben
\item[(a)] (Fixed Numerator $q$-grid Version) If $x>y\ge 0$ then
$$
\gm_q(x,y)<\gm_q(x,y+1).
$$
\item[(b)] (Fixed Denominator $q$-grid Version)  If $x\geq y\geq 0$, then
$$
\gm_q(x,y) <\gm_q(x+1,y).
$$
\item[(a)] (Fixed Sum $q$-grid Version)  If $x\geq y\geq 1$, then
$$
\gm_q(x,y)< \gm_q(x+1,y-1).
$$
\een
\eth

The rest of this paper is structured as follows.  In the next section we review the (ordinary) grid Markov numbers as introduced by Laguisquet et al.\ using $NE$ Christoffel paths and two matrices $A,B\in\SL(2,\bbZ)$.  In Section~\ref{mqa}, we introduce our $q$-analogue using the same lattice paths and two matrices $A(q),B(q)$ with polynomial entries.  There is a combinatorial way to view our polynomials using the generating function for ideals in fence posets and that will be the focus of Section~\ref{iuf}.  Section~\ref{qmr} is dedicated to proving Theorem~\ref{q-grid:thm} using both the matrix and fence models.  In fact, we give an algorithm for constructing such proofs.   We end with a section of comments, open problems and a conjecture.  Among other things, we prove a uniqueness result for the $\gm_q(x,y)$ in Theorem~\ref{mmq:uni}.

\section{Markov numbers and their grid generalization}

In this section we will collect the information we will need about the grid Markov numbers.
Let $\{a,b\}^*$ be the {\em Kleene closure} of $\{a,b\}$ which is all finite words $\bw=w_1 w_2\ldots w_n$ using this set as alphabet.   The {\em empty word} is denoted $\ep$. The {\em length} of $\bw$ is the number, $n$, of letters it contains and we will use the notation
\begin{align*}
\#\bw &= \text{ the length of $\bw$},  \\
\#_a(\bw) &= \text{ the number of $a$'s in $\bw$},\\
\#_b(\bw) &= \text{ the number of $b$'s in $\bw$}.
\end{align*}
We will also use $|\bw|$ for the length.  The word
\beq
\label{w53}
\bw = aabaabab
\eeq
has $\#\bw= |\bw|=8$, $\#_a(\bw)=5$, and $\#_b(\bw)=3$.
 An {\em $a$-run} in $\bw$ is a maximal consecutive subsequence consisting only of $a$'s.  A {\em $b$-run} is defined similarly, and a {\em run} refers to either.  The word in~\eqref{w53} has six runs which are, from left to right: $aa$, $b$, $aa$, $b$, $a$, and $b$.  Given any word over any alphabet, we will use this run terminology in the same way.

A {\em $NE$-lattice path from $(x,y)$ to $(x',y')$} will be a path in the integer lattice $\bbZ^2$ which takes unit steps north and east, starts at $(x,y)$, and ends at $(x',y')$. 
In Figure~\ref{fig:w3/5} a $NE$-path from $(0,0)$ to $(5,3)$ is shown in red.
The path is {\em trivial} if $(x,y)=(x',y')$ and {\em nontrivial} otherwise.  In what follows, we will standardize our paths to begin at the origin unless otherwise specified.
We represent such a standardized path by $\bw\in\{a,b\}^*$ where each east step is denoted by $a$ and each north step by $b$.  For the red path in Figure~\ref{fig:w3/5}, the corresponding word is
 given in~\eqref{w53}.
Since there is clearly a bijection between $\bw\in\{a,b\}^*$ and lattice paths starting at the origin with east and north steps, we will henceforth not make any distinction and refer to  $\bw$ as we would a path. 

\begin{figure}
    \centering
\begin{tikzpicture}[scale=1.3]
\draw[dotted] (0,0) grid (5,3);
\draw (0,0)--(5,3);
\draw(2.3,1.7) node{$\ell_{3/5}$};
\draw[thick,red] (0,0)--(2,0)--(2,1)--(4,1)--(4,2)--(5,2)--(5,3);
\draw(.5,-.2) node{$a$};
\draw(1.5,-.2) node{$a$};
\draw(2.2,.5) node{$b$};
\draw(2.5,.8) node{$a$};
\draw(3.5,.8) node{$a$};
\draw(4.2,1.5) node{$b$};
\draw(4.5,1.8) node{$a$};
\draw(5.2,2.5) node{$b$};
\draw(-.2,-.2) node{$(0,0)$};
\draw(5.2,3.2) node{$(5,3)$};
\end{tikzpicture}
    \caption{Constructing the Christoffel path $\bc_{5,3}$}
    \label{fig:w3/5}
\end{figure}

To make the connection with Markov numbers, consider one of the  standard sets of generators for $\SL(2,\bbZ)$
$$
A =\left(\barr{cc} 1 & 1 \\ 1 & 2\earr\right)
\text{ and } B =\left(\barr{cc} 2 & 1 \\ 1 & 1\earr\right).
$$
Associate with any $\bw\in\{a,b\}^*$ the matrix $M^\bw$ obtained by replacing each $a$ in $\bw$ with $A$ and each $b$ in $\bw$ with $B$.  For the word $\bw$ in~\eqref{w53} we have
\beq
\label{M53}
M^\bw = A A B A A B A B = 
\left(\barr{cc} 612 & 433 \\  971 &  687 \earr\right).
\eeq
The {\em grid Markov number of $\bw$} is defined to be
$$
m(\bw) = M_{1,2}^\bw
$$
where, for any matrix $M$, we let $M_{i,j}$ be the entry in row $i$ and column $j$.  Returning to our example,
$$
m(aabaabab) 
=  \left(\barr{cc} 612 & 433 \\  971 &  687 \earr\right)_{1,2} = 433.
$$

To recover the usual Markov numbers $m_{y/x}$ where $y\le x$ are relatively prime, we pick out
a particular path to $(x,y)$. For any $(x,y)\in\bbN^2$ we define $\ell_{x,y}$ to be the line segment from the
origin to $(x,y)$.  
Note that, for $y>0$ and $0\le i\le x$, the highest lattice point weakly below $\ell_{x,y}$  with $x$-coordinate $i$ is
$(i,\fl{iy/x})$.
The {\em (generalized) Christoffel path} to $(x,y)$ is the $NE$-lattice path $\bc_{x,y}$ which
\ben
\item[(C1)] starts at $(0, 0)$, ends at $(x,y)$, and
\item[(C2)] for $y>0$ and $0\le i\le x$, the highest point of $\bc_{x,y}$  with $x$-coordinate $i$ is
$(i,\fl{iy/x})$.
\een
We also call $\bc_{x,y}$ a {\em (generalized) Christoffel word}. 
The reader should take notice that we are using north and east steps to define the Christoffel path rather than diagonal and east steps which is another of the standard conventions.  Furthermore, we are defining such paths for all $(x,y)\in\bbN^2$, not just those where $\gcd(x,y)=1$.
In Figure~\ref{fig:w3/5}, the red path is $\bc_{5,3}$. Note that $\bc_{x,y}$  will contain all lattice points on $\ell_{x,y}$ . So, if
$x,y$ are not relatively prime then $\bc_{x,y}$ will pass through the lattice points interior to  $\ell_{x,y}$ and will, in fact, be the $d$th power of $\bw_{x/d,y/d}$ where $d=\gcd(x,y)$.

In
the next result, we collect some properties of $\bc_{x,y}$ which will be useful in the sequel. In it,
we use $\fl{\cdot}$ for the floor (round-down) function.  
\bpr
\label{run:pro}
For all $(x,y)\in\bbN^2$ we have the following.
\ben
\item[(a)]  The number of $a$'s and $b$'s in $\bc_{x,y}$ satisfy
\begin{align*}
\#_a(\bc_{x,y}) &= x,\\
\#_b(\bc_{x,y}) &= y.\\
\end{align*}
\item[(b)] The path $\bc_{x,y}$ stays weakly below $\ell_{x,y}$ and there are no lattice points interior to the polygon enclosed by them.
\item[(c)]  If  $x\neq 0$ then $\bc_{x,y}$ begins with $a$. 
And if $y\neq 0$ then $\bc_{x,y}$ ends with $b$.
\item[(d)]  If $x\ge y\ge 0$ and  $\br$ is any $b$-run of $\bc_{x,y}$ then $\#\br=1$.  And if $\br,\bs$ are any two $a$-runs then
$$
|\#\br -\#\bs|\le 1.
$$
\een
\epr
\begin{proof}
(a)  Any $NE$-path from $(0,0)$ to $(x,y)$ must take $x$ steps east and $y$ steps north.

\medskip

(b)  As previousl noted, $(i,\fl{yi/x})$ is the hightest lattice point below $\ell_{x,y}$ on the vertical line with $x$-coordinate $i$.  So, by (C2), the path must stay weakly below the line segment.  By the same token, there can be no interior lattice points.

\medskip

(c) Both statements follow from (a) and the fact that $\bc_{x,y}$ stays weakly below $\ell_{x,y}$.

\medskip

(d) For the first assertion, suppose there is a $b$-run of $\bc_{x,y}$ of length at least $2$ on the vertical line through $(i,0)$.   The run must contain the highest point of $\bc_{x,y}$ on this line and be preceded by an $E$-step from the highest point on the vertical line through $(i-1,0)$.  So, using part (b) and our assumption, we have
$\fl{yi/x}-\fl{y(i-1)/x}\ge 2$ which cannot be if $y/x\le1$. 

The statement about $b$-runs is proved similarly by assuming $|\#\br -\#\bs|\ge2$ and deriving a contradiction.
\end{proof}

Generalize $m_{y/x}$ to all $(x,y)\in\bbN^2$ by defining this point to have {\em grid Markov number}
\beq
\label{grM:def}
m_{x,y} = m(\bc_{x,y}).
\eeq
We now have everything in place to collect together some of the main results in~\cite{LPTV:mnf}.
\bth[\cite{LPTV:mnf}]
\label{m(c(p,q))}
Suppose $(x,y)\in\bbN^2$.
\ben
\item[(a)] If $x\ge y\ge 0$ and $\gcd(x,y)=1$ then
$$
m_{x,y}=m_{y/x}.
$$
\item[(b)]  For any $(x,y)$ we have
$$
m_{x,y} = \min_{\bw \text{ to } (x,y)} m(\bw).
$$
\item[(c)]  For any $(x,y)$ we have

\vs{10pt}

\eqed{
m_{x,y} = m_{y,x}.
}
\een
\eth

\section{The $q$-grid Markov numbers via matrices}
\label{mqa}

Let $q$ be a variable.   We partially order polynomials $f(q),g(q)\in\bbZ[q]$ by defining $f(q)\le g(q)$ if $g(q)-f(q)$ is a polynomial with nonnegative coefficients.  Note that if $f(q)\le g(q)$ then
\begin{align*}
f(q) + h(q) \le g(q) + h(q) &\text{ for all $h(q)\in\bbZ[q]$},\\
f(q)  h(q) \le g(q)  h(q) &\text{ for  $h(q)\ge0$}.\\
\end{align*}

Our $q$-analogues of the matrices $A$ and $B$ are
\begin{align*}
A(q) &=\left(
\barr{cc}
q^2   &  q\\
q^2   & 1+q
\earr
\right),
\\
B(q) &=\left(
\barr{cc}
q+q^2   &  1\\
q   & 1
\earr
\right),
\end{align*}
Note that $A(1)=A$ and $B(1)=B$.

Associate with any $\bw\in\{a,b\}^*$ the matrix $M(q)^\bw$ obtained by replacing each $a$ in $\bw$ with $A(q)$ and each $b$ in $\bw$ with $B(q)$.  For example, if $\bw=aab$
\begin{align*}
 M(q)^\bw &= A(q) A(q) B(q) \\[5pt]
 &= 
\left(\barr{cc} 
q^2 + q^3 + 2q^4 + 2q^5 + q^6           &              q + q^2 + 2q^3 + q^4\\
q + 2q^2 + 2q^3 + 3q^4 + 2q^5 + q^6     &       1 + 2q + 2q^2 + 2q^3 + q^4
\earr\right).   
\end{align*}

The {\em matrix $q$-grid Markov number of $\bw$} is defined to be
$$
\gm_q(\bw) = M(q)_{1,2}^\bw.
$$
In particular, using a Christoffel word, we let
$$
\gm_q(x,y) = M(q)^{\bc_{x,y}}_{1,2}.
$$
Continuing the above example, since $\bc_{2,1}=aab$ we have
$$
\gm_q(2,1) = q + q^2 + 2q^3 + q^4.
$$
A list of $q$-grid Markov numbers $\gm_q(x,y)$ for $0\le x,y\le 2$ will be found in Figure~\ref{grid:fig}.

\begin{figure}
    \centering
\begin{tikzpicture}[scale=.8]
\draw (0,-.3) node{$0$};
\draw (3,-.3) node{$1$};
\draw (9,-.3) node{$2$};
\draw (17,-.3) node{$3$};
\draw (-.3,0) node{$0$};
\draw (-.3,2) node{$1$};
\draw (-.3,4) node{$2$};
\draw (-.3,6) node{$3$};
\draw (0,0)--(17,0) (0,2)--(17,2) (0,4)--(17,4) (0,6)--(17,6)
(0,0)--(0,6) (3,0)--(3,6) (9,0)--(9,6) (17,0)--(17,6)
;
\draw(.3,.4) node{$0$};
\draw(3.5,.4) node{$q$};
\draw(10.5,.4) node{$q+q^2+q^3$};
\draw(.3,2.4) node{$1$};
\draw(4,2.4) node{$q+q^2$};
\draw(11.2,2.4) node{$q+q^2+2q^3+q^4$};
\draw(1.3,4.4) node{$1+q+q^2$};
\draw(5.2,4.4) node{$q+2q^2+q^3+q^4$};
\draw(12.6,4.4) node{$q+2q^2+3q^3+3q^4+2q^5+q^6$};
\end{tikzpicture}
    \caption{$q$-grid Markov numbers $\gm_q(x,y)$ for $0\le x,y\le 2$}
    \label{grid:fig}
\end{figure}

Define
$$
U(q) = \left(\barr{cc}
0   & -1\\
q   & 0 
\earr\right).
$$
We next state some useful relationships between $A(q)$, $B(q)$, and $U(q)$, giving a $q$-version of Property~9 from~\cite{LPTV:mnf}.  All of them are easy calculations, so the details are omitted.  Note that for a matrix $M(q)$ with entries in $\bbZ[q]$ we write $M(q)\ge 0$ if
$M(q)_{i,j}\ge 0$ for all indices $i,j$, and similarly for 
$M(q)_{i,j}\le 0$.
\ble
\label{ABU}
We have the following relations.
\begin{enumerate}
\item[(a)] $A(q) B(q) - B(q) A(q) = (1+q^3) U(q)$.
\item[(b)] $A(q) U(q) A(q) =B(q) U(q) B(q)= q^2 U(q)$.
\item[(c)] $A(q) U(q) B(q) =
\left(\barr{cc}
q^4             & 0\\
q^2 + q^3 + q^4 & q
\earr\right) \ge 0.
$
\item[(d)] $B(q) U(q) A(q) =
\left(\barr{cc}
-q^4    & -q-q^2-q^3\\
0       & -q
\earr\right) \le 0.
$\hqed
\end{enumerate}
\ele

An {\em factor} of a word $\bw$ is a consecutive subword $\bv$.  So, one can write $\bw$ as a concatenation
$$
\bw = \bw_1 \bv \bw_2
$$
for a certain prefix $\bw_1$ and suffix $\bw_2$.
We wish to see what happens to $m_q(\bw)$ if one replaces a factor equal to $ab$ with one equal to $ba$.  To state the result, it will be convenient to
define the {\em reversal} of $\bw = w_1 w_2\ldots w_n$ to be
$$
\ol{\bw} = w_n w_{n-1} \ldots w_1.
$$
The following lemma lifts Lemma~10 from~\cite{LPTV:mnf} to the $q$ case.
\ble
\label{ab-ba}
Suppose $\bw\in\{a,b\}^*$ can be written as
$$
\bw = \ol{\bw}_1 a b \bw_2
$$
for certain $\bw_1, \bw_2$.  Let $\bu$ be the longest common prefix of both $\bw_1$ and $\bw_2$.
\ben
\item[(a)]  We have
$$
\gm_q(\ol{\bw}_1 a  b \bw_2) \ge \gm_q(\ol{\bw}_1 b  a \bw_2)
$$
if and only if $\bw_1=\bu a \bu_1$ and $\bw_2=\bu b \bu_2$.  Furthermore, we have equality if and only if $\bu_1=\bu_2=\ep$.
\item[(b)]  We have
$$
\gm_q(\ol{\bw}_1 a  b \bw_2) < \gm_q(\ol{\bw}_1 b  a \bw_2)
$$
if and only if $\bw_1 = \bu$, or $\bw_2 =\bu$, or both 
$\bw_1=\bu b \bu_1$ and $\bw_2=\bu a \bu_2$.
\een
\ele
\begin{proof}
We start by proving sufficiency of the first part of (a). Apply Lemma~\ref{ABU} parts (a), (b), and then (c).  This gives
\begin{align*}
 \gm_q(\ol{\bw}_1 a b \bw_2) -\gm_q(\ol{\bw}_1 b  a \bw_2)  
&=\left[M(q)^{\ol{\bw}_1}\ [A(q) B(q) - B(q) A(q)]\ M(q)^{\bw_2}\right]_{1,2}\\
&=  (1+q^3) \cdot \left[M(q)^{\ol{\bu}_1} A(q) M(q)^{\ol{\bu}} U(q) M(q)^{\bu} B(q) M(q)^{\bu_2}\right]_{1,2}\\
& = q^{2|\bu|} (1+q^3) \cdot \left[M(q)^{\ol{\bu}_1} A(q)  U(q)  B(q) M(q)^{\bu_2}\right]_{1,2}\\
& = q^{2|\bu|} (1+q^3) \cdot \left[M(q)^{\ol{\bu}_1} \left(\barr{cc}
q^4             & 0\\
q^2 + q^3 + q^4 & q
\earr\right)
     M(q)^{\bu_2}\right]_{1,2}\\
&\ge 0.
\end{align*}
The final inequality follows from the fact that the scalar factor and all polynomials in the matrices of the product have nonnegative coefficients.  And since the polynomials in $A(q)$ and $B(q)$ are nonzero, the only way for this product to have a $(2,1)$-entry equal to $0$ is if $\bu_1=\bu_2=\ep$.  This proves the ``furthermore" statement in part (a).

To complete the proof, it suffices to prove the sufficiency of (b) since all possibilities for $\bw_1$ and $\bw_2$ are found in the two parts.  The demonstration is similar to that in the previous paragraph, with the use of Lemma~\ref{ABU} part (c) replaced by part (d).  The details are left to the reader.
\end{proof}

We will now prove a $q$-analogue of Theorem~\ref{m(c(p,q))} (b), namely, that for any $(x,y)\in\bbN^2$ and any path $\bw$ to $(x,y)$ we  have the inequality $\gm_q(x,y)\le \gm_q(\bw)$.  
Given a point $(s,t)$ and a line segment $\ell$ in the plane, we will say that $(s,t)$ is {\em strictly below} $\ell$ if $\ell$ contains a point of the form $(s,t')$ where $t<t'$.   Terms such as {\em weakly above} are defined similarly. We use the same terminology with a point and a lattice path.  We will also say that a path is weakly below $\ell$ if every point of the path is weakly below a point of $\ell$.
Given a point $(s,t)\in\bbN^2$ which is weakly below or strictly above $\ell$, we denote by $\de_\ell(s,t)$ the {\em signed vertical distance} from $\ell$ to $(s,t)$.  So, for $s\neq 0$, we have
$$
\de_\ell(s,t) = t - (y/x) s = \frac{tx - sy}{x}.
$$
Since the distance is signed, we have $\de_\ell(s,t)\le 0$ or $> 0$ depending on whether $(s,t)$ is weakly below or strictly above $\ell$, respectively. 

The proof of our  $q$-analogue of Theorem~\ref{m(c(p,q))} (b) will break into two cases depending on $\bw$'s geometric relation to $\ell_{x,y}$.  We begin with the case when the path contains a point strictly above the line segment.
\begin{prop}
\label{aboveEll}
Suppose $(x,y)\in\bbN^2$ and $\bw$ is a lattice path to $(x,y)$ containing a point strictly above $\ell=\ell_{y/x}$.  Then there is a $\bw'$ weakly below $\ell$ with $\gm_q(\bw)> \gm_q(\bw')$.
\end{prop}
\begin{proof}
We can assume $x,y\neq 0$ since the result is vacuous in those cases.
  We induct on the number of lattice points of $\bbN^2$ weakly below $\bw$.  To do this, we find a factor of $\bw$ of the form $ba$ and replace it by $ab$. Note that  such interchanges will eventually result in a $\bw'$ weakly below $\ell$.  And if $\gm_q$ strictly decreases after each interchange, the proposition is proved.

Let $(s,t)\in\bw$ be a lattice point such that the pair $(\de_\ell(s,t),s)$ is maximum in lexicographic order over all points of $\bw$. In other words, from the points with maximal vertical distance from $\ell$, we pick the rightmost one. Note that $(s,t)$ is strictly above $\ell$ since $\bw$ contains such points.
It follows that $(s,t)$ is neither the first nor the last lattice point on $\bw$ and thus is both preceded and followed by a step of $\bw$. The maximality condition now implies that the preceding step is vertical while the following one is horizontal.
Indeed, if it were preceded by a horizontal step then $(s-1,t)$ would be on $\bw$, but 
$\de_\ell(s-1,t)>\de_\ell(s,t)$ which is a contradiction.  A similar difficulty is encountered if the step following $(s,t)$ is vertical.

Now we can write 
\beq
\label{w1baw2}
\bw = \ol{\bw}_1 b a \bw_2.
\eeq
where $\ol{\bw}_1 b$ is the prefix up to $(s,t)$.
Let $\bu$ be the longest common prefix of $\bw_1$ and  $\bw_2$.  To finish the proof, it suffices to show that we are not in case (a) of Lemma~\ref{ab-ba}.  We argue by contradiction and assume
\begin{align*}
\bw_1 = \bu a \bu_1,\\
\bw_2 = \bu b \bu_2,
\end{align*}
so that
$$
\bw = \ol{\bu}_1 a \ol{\bu} ba \bu b \bu_2.
$$

\begin{figure}
    \centering
\begin{tikzpicture}
    \foreach \x in {0,1,...,8} {
        \foreach \y in {0,1,...,7} {
            \fill (\x,\y) circle (2pt);
        }
    }
\draw (0,0)--(8,7) (0,0)--(1,0)--(1,3)--(2,3)--(2,4)--(4,4)--(4,5)--(7,5)--(7,7)--(8,7);
\draw(4.6,3.4) node{$\ell_{7/8}$};
\filldraw(1,3) circle(5pt);
\filldraw(4,5) circle(5pt);
\filldraw(7,7) circle(5pt);
\draw(-.4,-.4) node{$(0,0)$};
\draw(.7,1.5) node{$\ol{\bu}_1$};
\draw(.3,3.3) node{$(s_1,t_1)$};
\draw(1.5,3.3) node{$a$};
\draw(2.7,4.3) node{$\ol{\bu}$};
\draw(3.7,4.5) node{$b$};
\draw(3.4,5.3) node{$(s,t)$};
\draw(4.5,5.3) node{$a$};
\draw(5.7,5.3) node{$\bu$};
\draw(6.7,6.5) node{$b$};
\draw(6.3,7.3) node{$(s_3,t_3)$};
\draw(7.5,7.3) node{$\bu_2$};
\draw(8.4,7.4) node{$(8,7)$};
\end{tikzpicture}
\begin{tikzpicture}
    \foreach \x in {0,1,2} {
        \foreach \y in {0,1} {
            \fill (\x,\y) circle (2pt);
        }
    }
\draw (0,0)--(2,0)--(2,1)--(0,1)--(0,0);
\filldraw(2,1) circle(5pt);
\draw(-.4,-.4) node{$(0,0)$};
\draw(1.3,-.4) node{$\bu$};
\draw(.7,1.4) node{$\ol{\bu}$};
\draw(2.4,1.4) node{$(s_2,t_2)$};
\end{tikzpicture}
    \caption{Illustrating the endpoints in the proof of Proposition~\ref{aboveEll}}
    \label{w:fig}
\end{figure}

Let 
\begin{align*}
(s_1,t_1) &= \text{ the endpoint of $\ol{\bu}_1$},\\
(s_2,t_2) &= \text{ the endpoint of $\bu$} = \text{ the endpoint of $\ol{\bu}$},\\
(s_3,t_3) & = \text{ the endpoint of $\ol{\bu}_1 a \ol{\bu} ba \bu b$},
\end{align*}
where all paths start at $(0,0)$.  
See Figure~\ref{w:fig} for an example, noting that since we are arguing by contradiction, the example can not satisfy all the desired requirements.
Since $\ol{\bu}_1 a \ol{\bu} b$ is the prefix of $\bw$ ending at $(s,t)$ we have
$$
(s_1,t_1) + (1,0) + (s_2,t_2) + (0,1) = (s,t).
$$
Similarly considering $\ol{\bu}_1 a \ol{\bu} ba \bu b$ gives
$$
(s,t) + (1,0) + (s_2,t_2) + (0,1) = (s_3,t_3).
$$
Adding these equations and canceling results in
$$
(s_1,t_1) + (s_3,t_3) = 2 (s,t).
$$
From this it follows that
$$
\de_\ell(s_1,t_1)+\de_\ell(s_3,t_3)
= \frac{(t_1+t_3)x - (s_1+s_3)y}{x}
=2 \de_\ell(s,t).
$$
Now the maximality of $\de_\ell(s,t)$ forces 
$\de_\ell(s_1,t_1)=\de_\ell(s_3,t_3)=\de_\ell(s,t)$.  However, $s_3>s$ and so 
$(\de_\ell(s_3,t_3),s_3)$ is lexicographically larger than $(\de_\ell(s,t),s)$.  This final contradiction finishes the proof.
\end{proof}

We now wish to consider the case of paths weakly below $\ell$. To do so we will have to introduce a new way of looking at $\gm_q(\bw)$ in terms of ideal generating functions on fence posets.

\section{Interpretation using fences}
\label{iuf}

\subsection{Fence posets and ideal polynomials}

Given a poset $(P,\le)$, an {\em ideal} $I$ of $P$ is $I\sbe P$ such that
$$
x\in I \text{ and } y\le x \implies y\in I.
$$
We let
$$
I(P) = \{I\sbe P \mid \text{$I$ is an ideal of $P$}\}.
$$
We will also need the generating function for ideals
which we will call the  {\em ideal polynomial}
$$
\fri(P)=\fri(P,q)=\sum_{I\in I(P)} q^{|I|}.
$$
Note that this polynomial is also called the {\em rank polynomial} of $P$ since it is the rank generating function of the distributive lattice constructed from $P$.

\begin{figure}
\begin{center}
	\begin{tikzpicture}
\draw (-1.5,0) node{$\cF(1,2,2)=$};
\draw (0,0)--(1,1)--(3,-1)--(5,1);
\fill (0,0) circle(.1) node[above,yshift=.17cm] {$v_L$} ;
\fill (1,1) circle(.1) node[above,yshift=.17cm] {$w$};
\fill (2,0) circle(.1) node[above,yshift=.17cm] {$x$};
\fill (3,-1) circle(.1) node[above,yshift=.17cm] {$y$};
\fill (4,0) circle(.1) node[above,yshift=.17cm] {$z$};
\fill (5,1) circle(.1) node[above,yshift=.17cm] {$v_R$} ;
\end{tikzpicture}.
\end{center}
    \caption{The fence poset $\cF(1,2,2)$}
    \label{122:fig}
\end{figure}

We will be particularly interested in a family of posets called fences.  They are indexed by compositions. A {\em composition} $\alpha=(\alpha_1,\alpha_2,\ldots,\alpha_\ell)$ of $n$  is list positive numbers summing up to $n$. The sum $|\alpha|=\sum_i \al_i = n$ is called the {\em size} of the composition, and $\ell=\ell(\alpha)$ is called its length. 
Given a composition $\alpha=(\alpha_1,\alpha_2,\ldots,\alpha_\ell)$ of $n$, 
the corresponding {\em fence poset}  $\mathcal{F}(\alpha)$ is the poset on $n+1$ nodes, whose Hasse diagram is given by $\alpha_1$ up steps $u$, followed by $\alpha_2$ down steps $d$, followed by $\alpha_3$ up steps $u$, and so on. For example, for the composition $\alpha=(1,2,2)$, we get the fence poset in Figure~\ref{122:fig}.
We also write $\cF(\al)$ as a word
$$
\cF(\al)=u^{\al_1} d^{\al_2} u^{\al_3} d^{\al_4} \cdots
$$
in the alphabet $\{u,d\}$ where $u$ and $d$ denote up and down, respectively.  Our example poset would be $\cF(1,2,2)=u d^2 u^2$.
The poset $\cF(1,2,2)$  has $17$ ideals
\begin{align*}
 &\emp, \{v_L\},  \{y\},  \{v_L,y\},  \{x,y\},  \{y,z\}, 
 \{v_L,x,y\}, \{v_L,y,z\},  \{x,y,z\},  \{y,z,v_R\}, \{v_L,w,x,y\}, \\
 &\{v_L,x,y,z\}, \{v_L,y,z,v_R\}, \{x,y,z,v_R\}, 
 \{v_L,w,x,y,z\}, \{v_L,x,y,z,v_R\}, \{v_L,w,x,y,z,v_R\}. 
\end{align*}
From this list we see that its ideal polynomial is 
$$
\fri(\cF(1,2,2))=1+2q+3q^2+4q^3+ 4 q^4 + 2q^5+q^6.
$$

\begin{figure}
    \centering
\begin{tikzpicture}
\draw(-2,1.5) node{$\cF(0,2,3,1,0) =$};
\fill(0,2) circle(.1);
\fill(1,1) circle(.1);
\fill(2,0) circle(.1);
\fill(3,1) circle(.1);
\fill(4,2) circle(.1);
\fill(5,3) circle(.1);
\fill(6,2) circle(.1);
\draw (0,2)--(2,0)--(5,3)--(6,2);
\draw(0,2.5) node{$v_L$};
\draw(6,2.5) node{$v_R$};
\end{tikzpicture}.
    \caption{The fence $\cF(0,2,3,1,0)$}
    \label{02310}
\end{figure}

We will also use the following less standard notations in this work for simplicity.
Given a composition $\al=(\alpha_1,\alpha_2,\ldots, \alpha_\ell)$ and $c\in\bbN$ we let
\begin{align*}
(c,\alpha) & =(c,\alpha_1,\alpha_2,\ldots, \alpha_\ell),\\
(\alpha,c) & =(\alpha_1,\alpha_2,\ldots, \alpha_\ell,c).
\end{align*}
In particular, we will use the notation $\cF(0,\al)$ to denote a fence poset starting with a down step instead of an up step. Intuitively, this fence starts with no up steps,
followed by $\al_1$ down steps, followed by $\al_2$ up steps, and so forth.     On the other end, $\cF(\al,0)=\cF(\al)$  since adding a step of length zero in any direction at the end does not change the poset.  See Figure~\ref{02310} for an example.
Zeros at either end of a poset do not change its length.

Now given a pair of integers $(c,d)$ (which may be negative) and a composition $\al$ of length at least $2$ we let
\begin{align*}
(c,d)+\alpha&=(\alpha_1+c,\alpha_2+d,\ldots, \alpha_\ell),\\
\alpha+(c,d)&=(\alpha_1,\alpha_2,\ldots, \al_{k-1}+c,\alpha_\ell+d).  
\end{align*}
Note that if, in either of these expressions, the resulting sequence $\be$ has negative numbers then we define $\cF(\be)$ to be the empty fence with no vertices.

An {\em oriented poset} $\mathbf{P}=(P,v_L,v_R)$ consists of a poset 
$P$ with two specialized vertices $v_L$ and $v_R$, called the {\em left vertex} and  {\em right vertex} respectively.  If $P=\cF(\al)$ is a fence then $v_L$ and $v_R$ are taken to be the vertices before the first step and after the last step, respectively.  See the previously displayed fences for  examples.
For an oriented poset $\bP$ we will use the notations $\fri(\bP)$ and $\fri(P)$ interchangeably.

Two oriented posets $\mathbf{P}=(P,v_L,v_R)$ and $\mathbf{Q}=(P,z_L,z_R)$
can be combined in two ways using  $v_R$ and $z_L$ to build a larger oriented poset. We can connect the two posets by letting $v_R < z_L$
to get the  oriented poset $\mathbf{P}\nearrow\mathbf{Q}$.   Alternatively, we can let
 $v_R > z_L$ to get the oriented poset $\mathbf{P}\searrow\mathbf{Q}$.
 Both posets have left vertex  $v_L$ and right vertex $z_R$.
In both cases, we call $\bP$ a {\em prefix} of the resulting posets.  A {\em suffix} is similarly defined.

We can keep track of these operations with $2\times 2$ matrices.  
If $R$ is a set of restrictions on ideals we will let 
$$
\fri(P)|_R=\sum_{I\in I(P) \text{ satisfies } R} q^{|I|}.
$$
For example, $\fri(P)|_{v \notin I}$ is the  sum over ideals not containing the vertex $v$. 
Now define the {\em down ideal matrix} of $\mathbf{P}=(P,v_L,v_R)$ to be
$$
\displaystyle \rmm^{\ssea}(\mathbf{P})=
\begin{pmatrix} \rnk(P) & -\rnk(P)|_{v_R\in I}\\[5pt] 
\rnk(P)|_{v_L \notin I} & -\rnk(P)|_{\substack{v_R\in I\\v_L \notin I}}
		\end{pmatrix},
$$ 
and the \emph{up ideal matrix} of $\mathbf{P}$
$$	
\displaystyle \drm^{\snea}(\mathbf{P})=
\begin{pmatrix} \rnk(P)|_{v_R\in I} & \rnk(P)|_{v_R\notin I}\\[5pt] \rnk(P)|_{\substack{v_R\in I\\v_L \notin I}} & \rnk(P)|_{\substack{v_R\notin I\\v_L \notin I}}
\end{pmatrix}.
$$
Note that we reserve the calligraphic $\cM$ for these matrices in contrast to the roman $M$ for matrices computed using $A(q)$ and $B(q)$.
By definition, the top-left entry $\rmm^{\ssea}(\mathbf{P})$ equals the ideal polynomial of the poset $P$. Alternatively, if we have $\drm^{\snea}(\mathbf{P})$, we can calculate $\rnk(P)$ by summing the entries in the top row. 
We can easily go between the up and down ideal matrices via the {\em tail flip} matrix 
$$
\tf=\begin{pmatrix}
				1&-1\\1&0
			\end{pmatrix}.
$$
In particular,
\begin{align*}
\drm^{\ssea}(\mathbf{P}) &=\rmm^{\snea}(\mathbf{P}) \cdot \tf\\[5pt]
\rmm^{\snea}(\mathbf{P}) &=\drm^{\ssea}(\mathbf{P}) \cdot \tf^{-1}.
\end{align*}

To calculate the matrix of an oriented poset obtained by connecting two others, we can use the following theorem.
\begin{thm}\cite{O:op}
\label{thm:oriented1} 
The ideal matrices for $\mathbf{P}\searrow\mathbf{Q}$ and $\mathbf{P}\nearrow\mathbf{Q}$ can be calculated from the ideal matrices for $\mathbf{P}$ 
and $\mathbf{Q}$ by matrix multiplication as follows
\begin{align*}
\rmm^{\ssea}(\mathbf{P}\searrow\mathbf{Q})=\rmm^{\ssea}(\mathbf{P})\cdot\rmm^{\ssea}(\mathbf{Q}),\qquad 
&\drm^{\snea}(\mathbf{P}\sea\mathbf{Q})=\rmm^{\ssea}(\mathbf{P})\cdot\drm^{\snea}(\mathbf{Q}),
\\[5pt]
\rmm^{\ssea}(\mathbf{P}\nea\mathbf{Q})=\drm^{\snea}(\mathbf{P}) \cdot\rmm^{\ssea}(\mathbf{Q}), \qquad 
&\drm^{\snea}(\mathbf{P}\nea\mathbf{Q})=\drm^{\snea}(\mathbf{P})\cdot\drm^{\snea}(\mathbf{Q}).\hqed
\end{align*}
\end{thm}

	\begin{figure}
	    \centering
 \begin{tikzpicture}[scale=.7]
\draw (0,0)--(1,1)--(3,-1);
\fill[white] (0,0) circle(.2) ;
\fill[red] (0,0) circle(.1) ;
\draw[red] (0,0) circle(.2);
\fill (1,1) circle(.1)  ;
\fill (2,0) circle(.1)  ;
\node[red] at (0,.5) {$v_L$};
\node[blue] at (3,-.5) {$v_R$};
\fill[blue] (3,-1) circle(.15)  ;
\node at (1.5,-2) {$\mathcal{F}(1,2)$};
\end{tikzpicture}\qquad \qquad 
\begin{tikzpicture}[scale=.7]
\draw (0,0)--(1,1);
\fill[white] (0,0) circle(.2) ;
\node[red] at (0,.5) {$z_L$};
\fill[red] (0,0) circle(.1) ;
\draw[red] (0,0) circle(.2);
\fill[blue] (1,1) circle(.15)  ;
\node[blue] at (1,1.5) {$z_R$};
\node at (1,-2) {${\mathcal{F}(1)}$};
\end{tikzpicture}
\qquad \qquad \begin{tikzpicture}[scale=.7]
\draw (0,0)--(1,1)--(3,-1)--(5,1);
\fill[white] (0,0) circle(.2) ;
\fill[red] (0,0) circle(.1) ;
\draw[red] (0,0) circle(.2);
\fill (1,1) circle(.1)  ;
\fill (2,0) circle(.1)  ;
\fill (3,-1) circle(.1)  ;
\fill (4,0) circle(.1)  ;
\node[blue] at (5,1.5) {$z_R$};
\fill[blue] (5,1) circle(.15)  ;
\node[red] at (0,.5) {$v_L$};
\node at (3,-2) {$\mathcal{F}(1,2)\!\nea\mathcal{F}(1)=\mathcal{F}(1,2,2)$};
\end{tikzpicture}
\caption{Combining $\mathcal{F}(1,2)$ and $\mathcal{F}(1)$ to obtain  
$\mathcal{F}(1,2)\!\nea\mathcal{F}(1)=\mathcal{F}(1,2,2)$}\label{fig:21ex}
\end{figure}

As an example, consider the concatenation depicted in Figure~\ref{fig:21ex}. 
Suppose we wish to compute the down ideal matrix for 
$\cF(1,2,2)=\mathcal{F}(1,2)\nea \cF(1)$.
For  $\mathcal{F}(1,2)$, we have the up ideal matrix
$$	
\displaystyle 
\drm^{\snea}({\mathcal{F}(1,2)})
=
\begin{pmatrix} \sum_{v_R\in I} q^{|I|} & \sum_{v_R\notin I} q^{|I|}\\ 
\sum_{v_R\in I, v_L \notin I} q^{|I|} & \sum_{v_R\notin I, v_L \notin I} q^{|I|}
\end{pmatrix}
=
\begin{pmatrix} 
q+2q^2+q^3+q^4 & 1+q\\ q+q^2 & 1
\end{pmatrix}.$$
And for $\cF(1)$ we have a down ideal  matrix of
$$	
\displaystyle 
\drm^{\ssea}({\mathcal{F}(1)})
=
\begin{pmatrix} \sum q^{|I|} & -\sum_{z_R\in I} q^{|I|}\\ 
    \sum_{z_L \notin I} q^{|I|} & -\sum_{z_R \in I, z_L \notin I} q^{|I|}
\end{pmatrix}
=
\begin{pmatrix} 1 + q + q^2& -q^2 \\ 
              1       &  0  
\end{pmatrix}.
$$
So, by the previous theorem,
\begin{align*}
\cM^{\ssea}(\cF(1,2,2)) 
&= 
\begin{pmatrix} 
q+2q^2+q^3+q^4 & 1+q\\ q+q^2 & 1
\end{pmatrix}
\begin{pmatrix} 1 + q + q^2 & -q^2 \\ 
              1       &  0  
\end{pmatrix}
\\[10pt]
&=\left(\barr{cc}
 1+2q+3q^2+4q^3+ 4 q^4 + 2q^5+q^6 & -q^3-2 q^4 - q^5 - q^6 \\
1 + q + 2 q^2 + 2 q^3 + q^4     & -q^3-q^4
\earr\right).
\end{align*}
This final matrix can verified using the list of ideals of $\cF(1,2,2)$ given previously.

All fence posets can be constructed by combining posets with a single vertex by up and down steps.  So, the previous theorem gives us a method for constructing the up and down matrices of any fence from the matrices for one element oriented posets.
We will use the following notation 
\begin{align*}
U_q&:=\drm^{\snea}(\bullet)=\mupm{q},\\[5pt]
D_q &:=\rmm^{\ssea}(\bullet)=\mdom{q}.
\end{align*}
Note that
\beq
\label{DUT}
D_q=U_q\ \tf.
\eeq
Note also that we distinguish the matrix $U_q$ from $U(q)$ as defined previously.
As we will see shortly, $U_q$ and $D_q$ correspond to up and down steps in a fence, respectively.
For a composition $\al=(\al_1,\al_2,\ldots)$ we let
$$
M_q^\al = U_q^{\alpha_1}D_q^{\alpha_2}U_q^{\alpha_3}\cdots.
$$
We can now state the result which permits us to compute the up and down matrices of a fence from its composition, $U_q$, and $D_q$.
 \begin{thm}[\cite{O:op}] 
 \label{thm:updown} 
 For any composition $\al$ we have
 \begin{align*}
\cM^{\ssea}(\cF(\al)) &= M_q^\al\ D_q,\\
\cM^{\snea}(\cF(\al)) &= M_q^\al\  U_q.
 \end{align*}
 In particular,

 \vs{10pt}

 \eqqed{
 \fri(\cF(\al)) = (M_q^\al\ D_q)_{1,1}.
 }
 \end{thm}

Consider the example depicted in Figure~\ref{fig:21ex}. In the language of $D_q$ and $U_q$, we have
$$ 
\drm^{\snea}(\mathcal{F}(1,2))=U_q D_q^2U_q \qquad \text{and}\qquad \drm^{\ssea}(\mathcal{F}(1))=U_q D_q.
$$
Combining these expressions gives
$$
U_q D_q^2U_q^2D_q=M_q^\al\ D_q=\drm^{\ssea}(\mathcal{F}(1,2,2))
$$
which can be checked by multiplying out the product of $U_q$'s and $D_q$'s.

\subsection{Connection with the $q$-grid Markov numbers}

In this section, we will see that each grid Markov polynomial $\gm_q(x,y)$ can be expressed as the number of ideals of a fence poset.  The crucial definition is as follows

\bde 
\label{alw}
Given word a $\bw\in\{a,b\}^*$, we define a partition $\alpha_{\bw}$ by replacing each letter by $2$ if it is followed by a different letter; by the pair $1,1$ if it is followed by the same letter; or by $1$ if it is the last letter.
\label{def:connection}
\ede

For example, if $\bw= aababb$ then $\alpha_\bw= (1,1,2,2,2,1,1,1)$. Note that this definition associates a poset to any path $\bw$ from $(0,0)$ to $(x,y)$ a fence $\cF(\al_\bw)$.  We will use the abbreviation $\cF(\bw)=\cF(\al_\bw)$.
The following observation about $\cF(\bw)$ will be important.
\ble
\label{ud:lem}
If $\bw$ begins and ends with different letters then $\cF(\bw)$ ends with a down step.  If $\bw$ begins and ends with the same letter then $\cF(\bw)$ ends with an up step.
\ele
\begin{proof}
We have that $\cF(\bw)$ ends with a down step if and only if the length $\ell(\al_\bw)$ is even.  Every run of $\bw$ but the last contributes an even number of parts as pairs of $1$'s to $\al_\bw$.  And the
final run  contributes an odd number of parts because of the extra $1$.  Furthermore, $\al_\bw$ has one part for each pair of adjacent, unequal letters in $\bw$.  So, the total number of parts of $\al_\bw$ will be even precisely when $\bw$ begins and ends with different letters, finishing the proof.
\end{proof}

To prove our main theorem of this section, we will also need the following lemma which is easily verified by direct matrix multiplication.

\ble
\label{ABUD}
We have

\vs{10pt}

\eqqed{A(q)=\tf\ U_q^2 \qquad \text{and} \qquad
B(q)=D_q U_q.}
\ele

We now have everything in place to compare the matrix and fence models.
\begin{thm} 
\label{McM}
If $|w|\ge1$ then
\begin{equation}
\label{eq:con}
  M(q)^{\bw}=\begin{cases}
      \tf\ \drm^{\snea}(\mathcal{F}(\bw))& 
      \text{if $\bw$ begins with the letter $a$,}\\
     \drm^{\snea}(\mathcal{F}(0,\bw))& \text{if $\bw$ begins with the letter $b$.}\\
  \end{cases},\end{equation}
\end{thm}
\begin{proof}  
There are four cases depending on the first and last letter of $\bw$.  We will just give details when $\bw$ begins with $a$ and ends with $b$ as the others are similar.

By the assumption on $\bw$ we can write
$$
\bw = a^{m_1} b^{m_2} a^{m_3} b ^{m_4} \ldots a^{m_{2k-1}} b^{m_{2k}}
$$
for some $m_1,\ldots,m_{2k}>0$.  Using the definition of $M(q)^{\bw}$, Lemma~\ref{ABUD}, and~\eqref{DUT} gives
\begin{align*}
M(q)^{\bw}
&= A(q)^{m_1} B(q)^{m_2} A(q)^{m_3} \cdots B(q)^{m_{2k}}\\[5pt]
&=(\tf\ U_q^2)^{m_1} (D_q U_q)^{m_2} (\tf\ U_q^2)^{m_3} \cdots (D_q U_q)^{m_{2k}}\\[5pt]
& = \tf\ (U_q^2 \tf)^{m_1-1} U_q^2 (D_q U_q)^{m_2-1} (D_q U_q \tf) (U_q^2 \tf)^{m_3-1}
\cdots (D_q U_q)^{m_{2k}}\\[5pt]
&= \tf\ (U_q D_q)^{m_1-1} U_q^2 (D_q U_q)^{m_2-1} D_q^2 (U_q D_q)^{m_3-1}
\cdots (D_q U_q)^{m_{2k}-1} D_q U_q.
\end{align*}

On the other hand, using the definition of $\al_\bw$, we see that for $\bw$ as in the previous paragraph
\beq
\label{alw:eq}
\al_\bw = 1^{2 m_1 -2} 2 1^{2 m_2 -2} 2  \ldots 1^{2 m_{k-1} -2} 2 1^{2 m_{2k} - 1}.
\eeq
Applying Theorem~\ref{thm:updown}
\begin{align*}
\tf\ \drm^{\snea}(\mathcal{F}(\bw))
&= \tf\ \left[(U_q D_q)^{m_1-1} U_q^2 (D_q U_q)^{m_2-1} D_q^2  (U_q D_q)^{m_3-1} \cdots
(D_q U_q)^{m_{2k}-1} D_q\right] U_q.
\end{align*}
Since this agrees with our calculation of $M(q)^\bw$, we are done.
\end{proof}

The following corollary is immediately obtained after multiplying out the matrices in Equation~\eqref{eq:con}.

\begin{cor} 
\label{mmi(P)}
If $\bw$ is a lattice path to $(x,y)\in\bbN^2$ beginning with an $a$  and $\bP=(\cF(\bw),v_L,v_R)$, then

\begin{equation*}
 M(q)^\bw=
\begin{pmatrix} \rnk(\bP)|_{v_R\in I,v_L \in I} & \rnk(\bP)|_{v_R\notin I,v_L \in I}
\\[5pt]  
\rnk(\bP)|_{v_R\in I} & \rnk(\bP)|_{v_R\notin I,} \end{pmatrix}
\end{equation*}
In particular, taking $\bw$ to be a  Christoffel word corresponding to $(x,y)$,

\vs{10pt}

\eqqed{
\gm_q(x,y)= \rnk(\bP)|_{v_R\notin I,v_L \in I}.
}
\end{cor}

It can be useful to have a way to compute $\gm_q(x,y)$ with the ideals of a poset which do not have to satisfy restrictions on its vertices.  We present such a formula next.
\bde
\label{alxy:def}
Suppose that $(x,y)\in\bbN^2$ with $(x,y)\neq(0,0)$ and $\bw=\bc_{x,y}$. 
Define
$$
\al_{x,y}=
\begin{cases}
(-1) + \al_\bw + (-1) & \text{if $x=0$ or $y=0$,} \\
(-1) + \al_\bw + (-1,-1) & \text{else.} \\
\end{cases}
$$
\ede

The fences defined by $\al_{x,y}$ are the posets we seek.  
And we will abbreviate $\cF(\al_{x,y})=\cF_{x,y}$
Note that the next result does not cover the case  when $x=0$.  But that will be rectified in Subsection~\ref{sym} where we will explore a symmetry  between $\bc_{x,y}$ and $\bc_{y,x}$
\bth
\label{alxy:thm}
If $(x,y)\in\bbN^2$ with $x>0$, then
$$
\gm_q(x,y) = q \cdot \fri(\cF_{x,y}).
$$
\eth
\begin{proof}
There are two cases depending on whether $y=0$ or $y>0$.  We will give details for that latter as the other is similar and simpler.  Let $\bw=\bc_{x,y}$.  Note that, by Proposition~\ref{run:pro} (c), we have $\bw$ starting with $a$ and ending with $b$ since $x,y>0$.

Let $P=\cF(\bw)$.  Applying Corollary~\ref{mmi(P)} we see that, since the condition $v_L\in I$ contributes a factor of $q$,
\beq
\label{mmfri}
\gm_q(x,y)= \rnk(P)|_{v_R\notin I,v_L \in I}  
= q\cdot \fri(P\setm\{v_L\})|_{v_R\notin I},
\eeq
where $P\setm\{v_L\}$ is $P$ with $v_L$ removed.  
Also, let
\beq
\label{QF}
Q = \cF_{x,y}.      
\eeq

As previously remarked, $\bw$ starts with $a$ and ends with $b$.  
So, by Lemma~\ref{ud:lem}, the poset
$P$ must end with a single down step corresponding to the final $1$ in the composition, see Figure~\ref{fig:P}. Furthermore, $v_R\not\in I$ implies $t\notin I$.
And, by Definition~\ref{alxy:def}, $\al_{x,y}=(-1) + \al_\bw + (-1,-1)$.  Thus we have a poset isomorphism
$$
Q = \cF_{x,y} = \cF((-1) + \al_\bw + (-1,-1))
\iso P\setm\{v_L,t,v_R\}.
$$
So, $Q$ and $P\setm\{v_L,t,v_R\}$ have the same ideals up to relabeling.
This implies that we havee $\fri(Q) = \fri(P\setm\{v_L\})|_{v_R\notin I}$ which, combined with~\eqref{mmfri} and~\eqref{QF}, finishes the proof.
\end{proof}

\begin{figure}
    \centering
    \begin{tikzpicture}
\draw (1,1)--(2,2)--(3,1) (-3,0)--(-2,1) (-2,1.5)--(-2,2)--(1,2)--(1,1.5);
\fill(-3,0) circle(.1);
\fill(-2,1) circle(.1);
\fill(1,1) circle(.1);
\fill[white](2,2) circle(.1);
\draw(2,2) circle(.1);
\fill[white](3,1) circle(.1);
\draw(3,1) circle(.1);
\draw(-2,1.3) node{$r$};
\draw(1,1.3) node{$s$};
\draw(2,2.3) node{$t$};
\draw(3,1.3) node{$v_R$};
\draw(-3,.4) node{$v_L$};
\draw(-4.5,1) node{$\cF(\bw)=$};
\draw(-.5,2.3) node{$\cF_{x,y}$};
\end{tikzpicture}
    \caption{The relationship between $\cF(\bw)$ and $\cF_{x,y}$ in the proof of Theorem~\ref{alxy:thm}}
    \label{fig:P}
\end{figure}

\subsection{Generalizing Lemma~\ref{ab-ba}}

In order to prove the analogue of Proposition~\ref{aboveEll} for lattice paths weakly below $\ell_{y/x}$, we will need to generalize Lemma~\ref{ab-ba} as follows.
An {\em $xy$-factor} is a factor $\bv$ which begins with the letter $x$ and ends with the letter $y$.
If $\bw\in\{a,b\}^*$ then we wish to examine what happens to $\gm_q(\bw)$ if one turns an $ab$-factor $\bv$ of $\bw$ into a $ba$-factor by replacing $\bv$ with $\bvb$ in $\bw$.  

We can use combinatorial properties of posets to express $M(q)^{\ol{\bw}}$ in terms of $\alpha_w$.
\begin{lem} 
\label{lem:flipwordmatrix}
Let $\bw\in\{a,b\}^*$ start with $a$ and end with $b$.
Define
$$
\alpha = \text{ $\alpha_w$ with the last part deleted}.
$$
Then we have 
\begin{equation}M(q)^{\ol{\bw}}=
\begin{pmatrix} 
\rnk(\cF(0,1,\alpha))|_{v_L\in I}&\rnk(\cF(0,1,\alpha))|_{v_L\notin I}\\
\rnk(\cF(0,1,\alpha))|_{v_L\in I, v_R \notin I} 
&\rnk(\cF(0, 1,\alpha))|_{v_L\notin I,v_R\notin I}
\end{pmatrix}
\label{eqn:5}\end{equation}
where $v_L$ and $v_R$ are the left and right vertices of $\cF(0,1,\alpha))$.
\end{lem}
\begin{proof} 
From Definition~\ref{alw} and the definition of $\alpha$ is is clear that
$\alpha_w=(\alpha,1)$ and $\alpha_{\ol{w}}=(\ol{\alpha},1)$ where $\ol{\alpha}$ is the reversal of $\alpha$.
By Equation~\eqref{eq:con} and the fact that $\ol{\bw}$ starts with $b$, we have
$$
M(q)^{\ol{\bw}}
=\drm^{\snea}(\mathcal{\cF}(0,\ol{\alpha},1))=
\begin{pmatrix} 
\rnk(\cF(0,\ol{\alpha},1))|_{v_R\in I}&\rnk(F(0,\ol{\alpha},1))|_{v_R\notin I}\\
\rnk(\cF(0,\ol{\alpha},1))|_{v_R\in I, v_L \notin I} &\rnk(\cF(0,\ol{\alpha},1))|_{v_R\notin I,v_L\notin I} \end{pmatrix}.$$

Now $\cF(\alpha_w)=\cF(\al,1)$ starts with an up step and, by Lemma~\ref{ud:lem}, ends with a down step. So, the same is true of $\cF(1,\al)$. Thus
$\cF(0,1,\al)$ starts with a down step and ends with an up step.
Similar reasoning shows that $\cF(0,\ol{\al},1)$ also starts with a down step and ends with an up step.  But $(1,\al)$ and $(\ol{\al},1)$ are reversals of each other.  Putting everything together, we see that the Hasse diagram of $\cF(0,1,\al)$ is just the reflection of the diagram for $\cF(0,\ol{\al},1)$ in a vertical line.  And such a reflection interchanges $v_R$ and $v_L$.  The lemma now follows.
\end{proof}

Lemma~\ref{lem:flipwordmatrix} allows us to generalize Lemma~\ref{ABU} (a), giving a $q$-analogue of~\cite[Lemma 13]{LPTV:mnf}.
\ble  
\label{lem:wb}  
For any word $\bw\in\{a,b\}^*$ starting with $a$ and ending with $b$, we have
\beq
\label{eq2:wb}
M(q)^\bw  - M(q)^{\ol{\bw}} = f(q) U(q)
\eeq
for some $f(q)> 0$.
\ele

\begin{proof} We keep the notation of the previous lemma and let $\cF(\al)$ have left vertex $x$.
Note that  $\cF(0,1,\alpha)$ is obtained from $\cF(\al)$ by adding an extra vertex $v_L$  with $v_L>x$ and keeping the same right vertex $v_R$.
Using the fact that if $v_L\in I$ for an ideal $I$ then $s\in I$, Lemma~\ref{lem:flipwordmatrix} can be rewritten
\begin{align*}
M(q)^{\ol{\bw}}
&=
\begin{pmatrix} 
\rnk(\cF(0,1,\alpha))|_{v_L\in I}&\rnk(\cF(0,1,\alpha))|_{v_L\notin I}\\[5pt]
\rnk(\cF(0,1,\alpha))|_{v_L\in I, v_R \notin I} 
&\rnk(\cF(0, 1,\alpha))|_{v_L\notin I,v_R\notin I}
\end{pmatrix}
\\[10pt]
&=
\begin{pmatrix} 
q\cdot \rnk(\cF(\alpha))|_{x\in I}&\rnk(\cF(\alpha))\\[5pt]
q\cdot \rnk(\cF(\alpha))|_{x\in I, v_R\notin I} &\rnk(\cF(\alpha))|_{v_R\notin I}.
\end{pmatrix}.
\end{align*}

Similarly $\cF(\alpha,1)$ is obtained from $\cF(\al)$ by adding an extra vertex $y<v_R$ and keeping the same left vertex $x$. Rewriting the formula from Corollary~\ref{mmi(P)}
and using the fact that $y\notin I$ implies $v_R\notin I$ gives
\begin{align*}
M(q)^\bw
&=
\begin{pmatrix} 
\rnk(\cF(\alpha,1))|_{x\in I, y \in I} & \rnk(\cF(\alpha,1))|_{x\in I, y\notin I}
\\[5pt]  
\rnk(\cF(\alpha,1))|_{y\in I} & \rnk(\cF(\alpha,1))|_{y\notin I,} 
\end{pmatrix}
\\[10pt]
&=
\begin{pmatrix} 
q\cdot \rnk(\cF(\alpha))|_{x \in I} & \rnk(\cF(\alpha))|_{x \in I,  v_R\notin I}
\\[5pt]  
q\cdot \rnk(\cF(\alpha)) & \rnk(\cF(\alpha))|_{v_R\notin I} \end{pmatrix}.
\end{align*}

Thus, using the previous expressions for $M(q)^{\bw}$ and $M(q)^{\ol{\bw}}$,
\begin{eqnarray*}
    M(q)^{{\bw}}-M(q)^{\ol{\bw}}&=&\begin{pmatrix}
    0 & \rnk(\cF(\alpha))|_{x \in I, v_R\notin I}-\rnk(\cF(\alpha))
\\[5pt]  
q\cdot  \rnk(\cF(\alpha))-q\cdot (\rnk(\cF(\alpha))|_{x \in I, v_R\notin I}& 0
    \end{pmatrix}\\[10pt]
&=&
(\rnk(\cF(\alpha))- \rnk(\cF(\alpha))|_{x \in I, v_R\notin I})\cdot
\begin{pmatrix}
0& -1 \\ q&0 
\end{pmatrix}
\\
&=&\rnk(F(\alpha))|_{x\notin I\text{ or } y \in I} \cdot U
\end{eqnarray*}
As $\rnk(\cF(\alpha))|_{v_0 \notin I\text{ or } v_k \in I}$ is the ideal polynomial of a non-empty subset of the ideals of $F(\alpha)$, it is $q$-positive.  This completes the proof.
\end{proof}

This result allows us to give a $q$-version of Lemma 13 from \cite{LPTV:mnf}.
\begin{cor}For any word $\bw\in\{a,b\}^*$ starting with $a$ and ending with $b$, we have
$$\gm_q(a\bw b)=\gm_q(a\ol{\bw}b).$$
\end{cor}
\begin{proof}
 Using the previous lemma and Lemma~\ref{ABU} (c) results in
 $$M^{a\bw b}-M^{a\ol{\bw} b}=f(q)\cdot A(q)U(q)B(q)=f(q)\begin{pmatrix}
        q^4&0\\q^2+q^3+q^2 &q.
    \end{pmatrix}$$ for some $f(q)>0$. As the top right entry of the difference is $0$, we have $\gm_q(a\bw b)=\gm_q(a\ol{\bw}b)$ which completes the proof.
\end{proof}

Finally, we obtained the desired a generalization of Lemma~\ref{ab-ba}.
\ble
\label{revv}
Suppose $\bw\in\{a,b\}^*$ can be written as
$$
\bw = \ol{\bw}_1 a \bv b \bw_2
$$
for certain $\bw_1, \bv, \bw_2$.  Let $\bu$ be the longest common prefix of both $\bw_1$ and $\bw_2$.
\ben
\item[(a)]  We have
$$
\gm_q(\ol{\bw}_1 a \bv b \bw_2) \ge \gm_q(\ol{\bw}_1 b \bvb a \bw_2)
$$
if and only if $\bw_1=\bu a \bu_1$ and $\bw_2=\bu b \bu_2$.  Furthermore, we have equality if and only if $\bu_1=\bu_2=\ep$.
\item[(b)]  We have
$$
\gm_q(\ol{\bw}_1 a \bv b \bw_2) < \gm_q(\ol{\bw}_1 b \bvb a \bw_2)
$$
if and only if $\bw_1 = \bu$, or $\bw_2 =\bu$, or both 
$w_1=\bu b \bu_1$ and $w_2=\bu a \bu_2$.
\een
\ele
\begin{proof}
We start by proving  sufficiency of the first part of (a). Apply Lemma~\ref{lem:wb}, Lemma~\ref{ABU} part (b), and then (c) in succession.  This gives
\begin{align*}
 \gm_q(\ol{\bw}_1 a \bv b \bw_2) -\gm_q \ol{\bw}_1 b \bvb a \bw_2  
&=\left[M(q)^{\ol{\bw}_1}\ [A(q) M(q)^\bv B(q) - B(q) M(q)^{\ol{\bv}} A(q)]\ M(q)^{\bw_2}\right]_{1,2}\\
&= f(q) \cdot \left[M(q)^{\ol{\bu}_1} A(q) M^{\ol{\bu}} U(q) M^{\bu} B(q) M(q)^{\bu_2}\right]_{1,2}\\
& = q^{2|\bu|} f(q) \cdot \left[M(q)^{\ol{\bu}_1} A(q)  U(q)  B(q) M(q)^{\bu_2}\right]_{1,2}\\
& = q^{2|\bu|} f(q) \cdot \left[M(q)^{\ol{\bu}_1} \left(\barr{cc}
q^4             & 0\\
q^2 + q^3 + q^4 & q
\earr\right)
     M(q)^{\bu_2}\right]_{1,2}\\
&\ge 0.
\end{align*}
The final inequality follows from the fact that $f(q)$ and all polynomials in the matrices of the product have nonnegative coefficients.  And since the polynomials in $A(q)$ and $B(q)$ are nonzero, the only way for this product to have a $(2,1)$-entry equal to $0$ is if $\bu_1=\bu_2=\emp$.  This proves the ``furthermore" statement in part (a).

To complete the proof, it suffices to prove the sufficiency direct of (b) since all possibilities for $\bw_1$ and $\bw_2$ are found in the two parts.  The demonstration is similar to that in the previous paragraph with the use of Lemma~\ref{ABU} part (c) replaced by part (d).  The details are left to the reader.
\end{proof}

\subsection{Lattice paths below $\ell_{y/x}$}

We now have everything in place to prove the analogue of Proposition~\ref{aboveEll} for paths weakly below $\ell_{y/x}$.
\begin{prop}
 \label{belowEll}   
 Suppose $(x,y)\in\bbN^2$ and $\bw$ is a lattice path to $(x,y)$ weakly below $\ell=\ell_{y/x}$.  Then  $\gm_q(\bw)\ge\gm_q(\bc_{x,y})$.
 \end{prop}
\bprf
As usual,  $x=0$ or $y=0$ are vacuous cases. And we trivially have equality if $\bw=\bc_{x,y}$.
So, assume $\bw\neq\bc_{x,y}$.

Now, let $(s,t)$ be the left-most lattice point on $\bw$ which is not on $\bc_{x,y}$.  Then $\bw$ enters $(s,t)$ with an $a$-step.  For if it were a $b$-step, then $(s,t)$ would be a lattice point strictly above $\bc_{x,y}$ and weakly below $\ell$ which contradicts the definition of a Christoffel path.  Note also that, since this is the first point of difference, $\bc_{x,y}$ must take a $b$-step from 
$(s-1,t)$ to $(s-1,t+1)$.  So, $(s-1,t+1)$ is weakly below $\ell$ which has slope $y/x$.  This implies that 
\beq
\label{de(s,t)}
\de_\ell(s,t)\le -1-y/x.
\eeq

In a similar manner, let $(s',t')$ be the right-most lattice point on $\bw$ which is not on $\bc_{x,y}$.  Arguing as in the previous paragraph, we see that step of $\bw$ leaving $(s',t')$ is a $b$-step to $(s',t'+1)$.  Also, $\bc_{x,y}$ enters $(s',t'+1)$ with an $a$-step. And
\beq
\label{de(s',t')}
\de_\ell(s',t')\le -1-y/x.
\eeq

Now factor
$$
\bw = \ol{\bw}_1 a \bv b \bw_2
$$
Where the $a$ and $b$ steps on $\bw$  are the ones discussed in the previous two paragraphs.  Let
$$
\bw' = \ol{\bw}_1 b \ol{\bv} a \bw_2.
$$
We will now consider the various cases in  Lemma~\ref{revv} and show how to complete the proof in each of them.

Suppose first that we are in case (a).  Then $\gm_q(\bw)\ge\gm_q(\bw')$.  There are now two subcases.
First suppose that $\bw'$ contains a point strictly above $\ell$.  But then, by the previous proposition $\gm_q(\bw')\ge\gm_q(\bc_{x,y})$ and we are done by transitivity.  Now consider what happens if $\bw'$ stays below $\ell$. From the previous discussion, $\bw'$ has a longer common prefix with $\bc_{x,y}$ than $\bw$ does.  Thus, that proof can be completed by reverse induction on the length of the longest common prefix.

We now show that case (b) of Lemma~\ref{revv} can never happen.
We will do this by contradiction, supposing that (b) holds.
  Let $\bu$ be the longest common prefix of $\bw_1$ and $\bw_2$.  Thus
\beq
\label{bwDec}
\bw = \ol{\bu}_1 \ol{\bu} a \bv b \bu \bu_2
\eeq
for certain words $\ol{\bu}_1$ and $\bu_2$ and
$$
\bw' =  \ol{\bu}_1 \ol{\bu}  b \ol{\bv} a \bu \bu_2.
$$
If both $w_1=\bu b \bu_1$ and $w_2=\bu a \bu_2$ then the contradiction is obtained in much the same way as in Proposition~\ref{aboveEll}.  So we will only give details when $\bw_1 = \bu$, or $\bw_2 =\bu$.

Starting all paths at the origin, we let
\begin{align*}
(s_1,t_1) &= \text{ the endpoint of $\ol{\bu}_1$},\\
(s_2,t_2) &= \text{ the endpoint of $\bu$} = \text{ the endpoint of $\ol{\bu}$},\\
(s_3,t_3) & = \text{ the endpoint of $\ol{\bu}_1  \ol{\bu} a \bv b \bu$},\\
\end{align*}
It follows that
$$
(s_1,t_1) + (s_2,t_2) + (1,0) = (s,t),
$$
and
$$
(s',t') + (0,1) + (s_2,t_2) = (s_3,t_3).
$$
Adding these equations and canceling gives
$$
(s_1,t_1) + (s_3,t_3) = (s,t) +(s',t') +(-1,1),
$$
so that $s_1+s_3 = s+s' - 1$ and $t_1+t_3 = t+t' +1$.
Using inequalities~\eqref{de(s,t)} and~\eqref{de(s',t')}, we have
\begin{align*}
 \de_\ell(s_1,t_1)+\de_\ell(s_3,t_3)
&= \frac{(t+t'+1)x - (s+s'-1)y}{x}\\[5pt]
&= \de_\ell(s,t)  + \de_\ell(s',t') + 1 + y/x\\[5pt]
&\le -1-y/x.  
\end{align*}

We are assuming $\bu_1=\ep$ or $\bu_2 = \ep$ so that either $(s_1,t_1)$ is the initial point of $\ell$ or $(s_3,t_3)$ is the final one.  It follow that $\de_\ell(s_1,t_1) = 0$ or $\de_\ell(s_3,t_3)=0$.  Now the previous displayed inequality becomes 
$\de_\ell(s_1,t_1)\le -1-y/x$ or $\de_\ell(s_3,t_3)\le -1-y/x$.  
We will give details for the case $\de_\ell(s_1,t_1)\le -1-y/x$, showing that $(s_1,t_1)$ is a point to the left of $(s,t)$ on $\bw$, but not $\bc_{x,y}$, which contradicts the definition of $(s,t)$.  When  $\de_\ell(s_3,t_3)\le -1-y/x$, we similarly get a contradiction by comparing $(s_3,t_3)$ and $(s',t')$.

So, suppose $\de_\ell(s_1,t_1)\le -1-y/x$ and consider $(s_1-1,t_1+1)$.  From the inequality and the fact that $\ell$ has slope $y/x$, we see that 
$(s_1-1,t_1+1)$ is weakly below $\ell$.  So $\bc_{x,y}$ contains a point 
$(s_1-1,t_1')$ where $t_1'\ge t_1 + 1$.  Hence there is no way $\bc_{x,y}$ can reach $(s_1,t_1)$ using steps $N$ and $E$.  This concludes the proof of this case and of the theorem.
\end{proof}

The previous proposition and Proposition~\ref{aboveEll} immediately give an important property of Christoffel paths and their associated Markov matrix polynomials, which is a $q$-analogue of Theorem~\ref{m(c(p,q))} part (b).
\begin{thm}  
\label{qMinThm}
 Suppose $(x,y)\in\bbN^2$ and $\bw$ is any lattice path to $(x,y)$.  It follows that we have $\gm_q(\bw)\geq \gm_q(x,y)$.  \hfill\qed
\end{thm}

\section{The $q$-deformed monotonicity results}
\label{qmr}

We can now  prove $q$-analogues of the grid theorems which arose from Aigner's 
 former Conjectures.  We will use the following methods to give uniform proofs.  The first is for matrices.

\vs{10pt}

\begin{center}
SUFFIX MATRIX METHOD FOR PROVING $\gm_q(x,y)>\gm_q(s,t)$
\end{center}
\ben
\item[(I)] 
\label{I}
Let $\bw=\bc_{x,y}$ so that
$$
\gm_q(x,y) = \gm_q(\bw).
$$
\item[(II)] 
\label{II}
Find a path $\bw'$ to $(s,t)$ such that
$$
\gm_q(\bw) > \gm_q(\bw')
$$
using the following two steps.
\ben
\item[(A)] Write $\bw,\bw'$ as concatenations
\begin{align*}
\bw &= \bu \bv,\\
\bw' &= \bu\bv',
\end{align*}
where $\bu$ is a common prefix, usually the longest one.
\item[(B)] Prove that
\begin{align*}
M(q)^\bv &= \left(\barr{cc} \al(q) &\be(q) \\ \ga(q) &\de(q) \earr\right), \\[10pt]
M(q)^{\bv'} &= \left(\barr{cc} \al'(q) &\be'(q) \\ \ga'(q) &\de'(q) \earr\right),
\end{align*}
where $\be(q)\ge \be'(q)$, $\de(q)\ge \de'(q)$ and at least one of these inequalities is strict. It follows that
\begin{align*}
  \gm_q(\bw) &= (M(q)^\bu M(q)^\bv)_{1,2}\\
  &= \be(q) M(q)^\bu_{1,1} + \de(q) M(q)^\bu_{1,2}\\
  &>\be'(q) M(q)^\bu_{1,1} + \de'(q) M(q)^\bu_{1,2}\\
  &= (M(q)^\bu M(q)^{\bv'})_{1,2} \\
  &= \gm_q(\bw').
\end{align*}
\een
\item[(III)] 
\label{III}
Combining  (I), (II), and Theorem~\ref{qMinThm}  we obtain
$$
\gm_q(x,y) = \gm_q(\bw)> \gm_q(\bw') \ge \gm_q(s,t)
$$
which is the desired inequality.
\een

To use fences, we will use what we call the Suffix Fence Method.
It is the same as the Suffix Matrix Method except that in Step (II) one proves $\gm_q(\bw)>\gm_q(\bw')$ using Corollary~\ref{mmi(P)}.  
Note that since $\bw$ is Christoffel and $x>0$, the word begins with an $a$ so that this result applies.
In particular, given the oriented posets 
$\bP=(\cF(\bw),v_L,v_R)$  and $\bQ=(\cF(\bw'),z_L,z_R)$ then it suffices to construct an injective, cardinality-preserving map
\beq
\label{f:def}
f:I(\bQ)|_{z_R\not\in I, z_L\in I}\
\ra\
I(\bP)|_{v_R\not\in I, v_L\in I}
\eeq
which is not surjective.  We will call this the Fence Method.

\subsection{Fixed denominator}

We begin with the vertical mononotonicity result for the $\gm_q(x,y)$.
\begin{thm}
\label{cdm}
If $(x,y)\in\bbN^2$ then $\gm_q(x,y)<\gm_q(x,y+1)$.   
\end{thm}
{\em Proof by matrices.}
We appeal to the Suffix Matrix Method, keeping the notation therein.
Let $\bw=\bc_{x,y+1}$.  It follows from Proposition~\ref{run:pro} (c) that we can write $\bw=\bw' b$ where $\bw'$ is the part of $\bw$ up to $(x,y)$.
In Step (II) (B), we let $\bu =\bw'$ so that $\bv=b$ and $\bv'=\ep$.  Thus
\begin{align*}
M(q)^\bv &= \left(\barr{cc} q+q^2 &\ 1\\ q & 1 \earr\right),\\[5pt]
M(q)^{\bv'} &= \left(\barr{cc} 1&0 \\ \0&1 \earr\right). \\
\end{align*}
Comparing the entries in the last columns we have 
$$
\be(q)=1>0=\be'(q) \text{ and } \de(q)=1=\de'(q).
$$
So we are done.
\hqed

\medskip
{\em Proof by fences.}
For this demonstration,  we will repeatedly use the fact that for a Christoffel word $\bc_{x,y}$ with $x,y>0$ we must have  prefix $a$ and suffix $b$ by Proposition~\ref{run:pro} (c).
Let $\bw =\bc_{x,y+1}$. Since $\bw$ is Christoffel with $x,y+1>0$ we have
$\bw = a\ldots b$.  We assume $|\bw|\ge3$ as the small lengths are easy to verify.

Now let $\bw'$ be $\bw$ with the last $b$ removed.  It is clear that $\bw'$ is a path to $(x,y)$.
We claim that $\cF(\bw)=\cF(\bw')ud$.  To see this, there are two cases depending on whether 
$\bw$ ends $ab$ or $bb$.  Since they are similar, we only give details for the former.
From the definitions, $\al_\bw= \be 21$ and $\al_{\bw'}=\be 1$ for some composition $\be$.  Applying Lemma~\ref{ud:lem} we obtain
$\cF(\bw) = {\bf f} u^2 d$ and $\cF(\bw') = {\bf f} u$ for some ${\bf f}\in\{u,c\}^*$, verifying the claim.  In fact, we have shown that for the corresponding oriented posts
$$
\bP=\bQ\nea \cF(0,1).
$$

Since $\bQ$ is a prefix of $\bP$, we can
 define the function in~\eqref{f:def} to be the map $f(I)=I$.  We need to show that $f$ is well defined in 
that if $I\in I(\bQ)|_{z_R\not\in I, z_L\in I}$ then also
$I\in I(\bP)|_{v_R\not\in I, v_L\in I}$.  Since $v_L=z_L$ the containment condition for the left vertex is satisfied.  And $v_R\not\in I$ since $\bQ$ is a proper prefix of $\bP$.  Finally, $I$ must be an ideal of 
$I(\bP)|_{z_R\not\in I, z_L\in I}$
since it is an ideal of $I(\bQ)|_{z_R\not\in I, z_L\in I}$, and in
$\bP=\bQ\nea \cF(0,1)$ we make $z_R$ smaller than the first vertex of $\cF(0,1)$.
The map $f$ is clearly injective and cardinality preserving.  And it is not surjective since any ideal of the co-domain containing $z_R$ will not be in the image of $f$. Thus, the requirements of the Fence Method  are satisfied and the theorem is proved.
\hqed

\subsection{Fixed numerator}

We next take care of the horizontal comparisons.
\begin{thm}
\label{s=0}
If $x\ge y\ge 0$ then $\gm_q(x,y)<\gm_q(x+1,y)$.   
\end{thm}
{\em Proof by matrices.}
Again, we will follow the outline and use the notation of the Suffix Method above.
Let $\bw=\bc_{x+1,y}$.
Since $x+1>y$ we have, from Proposition~\ref{run:pro} (c) and (d), that $\bw$ ends with $ab$. If $y=0$ then it is easy to apply the Suffix Method to powers of $A(q)$.  When $y>0$, there are now two cases depending on whether the letter before the final $ab$ is $a$ or $b$.  

If that letter is $a$ then write $\bw=\bu aab$ and let $\bw' = \bu ab$.  Clearly $\bw'$ ends at $(x,y)$.   Now in Step (II) (B) we have
$\bv = aab$ and $\bv'=ab$.  Translating into matrices gives
\begin{align*}
M(q)^\bv &= A(q)^2 B(q) = \left(\barr{cc} 
q^2 + q^3 + 2q^4 + 2q^5 + q^6             &  q + q^2 + 2q^3 + q^4\\ 
q + 2q^2 + 2q^3 + 3q^4 + 2q^5 + q^6     &  1 + 2q + 2q^2 + 2q^3 + q^4
\earr\right),\\[5pt]
M(q)^{\bv'} &= A(q) B(q) = \left(\barr{cc} 
q^2 + q^3 + q^4    &         q + q^2 \\ 
q + q^2 + q^3 + q^4   &      1 + q + q^2 \earr\right). 
\end{align*}
Entry comparison gives
\begin{align*}
 \be(q) &= q + q^2 + 2q^3 + q^4 > q+q^2 = \be'(q),\\
\de(q) &= 1 + 2q + 2q^2 + 2q^3 + q^4 > 1 + q + q^2 = \de'(q),   
\end{align*}
so we are done with this case.

If $\bw = \bu bab$ then we take $\bw'=bb$ and the argument is similar using the matrices
\begin{align*}
M(q)^\bv &= B(q) A(q) B(q) = \left(\barr{cc} 
q + q^2 + 2q^3 + 3q^4 + 2q^5 + q^6   &   1 + q + 2q^2 + 2q^3 + q^4\\ 
q + q^2 + 2q^3 + 2q^4 + q^5           &        1 + q + 2q^2 + q^3
\earr\right),\\[5pt]
M(q)^{\bv'} &= B(q)^2 = \left(\barr{cc} 
q + q^2 + 2q^3 + q^4    &       1 + q + q^2 \\ 
q + q^2 + q^3            &    1 + q \earr\right). 
\end{align*}
The reader should be able to make the necessary comparisons.
\hqed

\medskip

{\em Proof by fences.}
In our usual way, we let $\bw = \bc_{x+1,y}$.  Since $\bw$ begins with $a$ and ends with $b$ we can write 
$\bw=\bu a b^m$ for some $m\ge 1$ and word $\bu$.
Let $\bw' = \bu b^m$.  Clearly $\bw'$ ends at $(x,y)$.  There are now two cases depending on whether $\bu$ ends in an $a$ or a $b$.  We will do the former as the latter is similar.  Note that this forces $m=1$ by Proposition~\ref{run:pro} (d) and Lemma~\ref{bct}.

\begin{figure}
    \centering
\begin{tikzpicture}
\draw (-1,1)--(0,0)--(1,1)--(2,0)--(4,2)--(5,1);
\fill(-1,1) circle(.1);
\fill(0,0) circle(.1);
\fill(1,1) circle(.1);
\fill(2,0) circle(.1);
\fill(3,1) circle(.1);
\fill[white](4,2) circle(.1);
\draw(4,2) circle(.1);
\fill[white](5,1) circle(.1);
\draw(5,1) circle(.1);
\draw(-1,1.5) node{$o$};
\draw(0,.5) node{$p$};
\draw(1,1.5) node{$q$};
\draw(2,.5) node{$r$};
\draw(3,1.5) node{$s$};
\draw(4,2.5) node{$t$};
\draw(5.3,1.5) node{$v_R=z_R$};
\draw (-2,1) circle(1.5);
\draw(-2,1) node{$\cF(\bv)$};
\draw(-4,1) node{$\bP=$};
\end{tikzpicture}

\begin{tikzpicture}
\draw (-1,1)--(0,0)--(2,2)--(3,1);
\fill(-1,1) circle(.1);
\fill(0,0) circle(.1);
\fill(1,1) circle(.1);
\fill[white](2,2) circle(.1);
\draw (2,2) circle(.1);
\fill[white](3,1) circle(.1);
\draw(3,1) circle(.1);
\draw(-1,1.5) node{$o$};
\draw(0,.5) node{$p$};
\draw(1,1.5) node{$s$};
\draw(2,2.5) node{$t$};
\draw(3.3,1.5) node{$z_R=v_R$};
\draw (-2,1) circle(1.5);
\draw(-2,1) node{$\cF(\bv)$};
\draw(-4,1) node{$\bQ=$};
\end{tikzpicture}
    \caption{The poset containment of  Theorem~\ref{fnf}}
    \label{fnf1}
\end{figure}

With the assumptions of this case, we can write  
$\bw =\bv aab$ and $\bw'=\bv ab$ where $\bu=\bv a$
Appealing to Lemma~\ref{ud:lem}, we have that $\cF(\bw)$  must end with a down step corresponding to the last $b$.  Furthermore, since the last letter of $\bv$ is followed by another letter in $\bw$, we must have 
\begin{align*}
\cF(\bw)&=\cF(\bv)\sea\cF(aab)\\
&=\cF(\bv) duduud.
\end{align*} 
Similarly, the decomposition of $\bw'$ translates as 
$$\cF(\bw')=\cF(\bv) duud.
$$
Let $\bP=(\cF(\bw),v_L,v_R)$ and $\bQ=(\cF(\bw'),z_L,z_R)$.  We will view the vertices of $\bQ$ as a subset of the vertices of $\bP$ as shown in Figure~\ref{fnf1}, where the correspondence is indicated by giving vertices the same label.

We now define the map $f$ in~\eqref{f:def} by
$$
f(I) = \case{I}{if $s\not\in I$,}{I\cup\{r\}\setm\{s\}}{if $s\in I$.}
$$
To show $f$ is well defined, first consider the case where $s\not\in I$.  By definition of the domain of $f$ we have $z_R\not\in I$.  And this forces 
$t\not\in I$ since $I$ is an ideal.  
For this reason, these vertices are represented by open circles in Figure~\ref{fnf1}.
It follows that $I\sbe\cF(\bv)\cup\{p\}$ and so is still an ideal in $\bP$.  Furthermore, $v_L=z_L\in I$ and $v_R=z_R\not\in I$ so that $I\in I(\bP)|_{v_R\not\in I, v_L\in I}$.
Now suppose $s\in I$.  By the same reasoning as in the previous case $I\setm\{s\}$ is an ideal of $\cF(\bv)\cup\{p\}$ and so of $\cF(\bw)$.  And $r$ is minimal in $\cF(\bw)$ so that $I\cup\{r\}\setm\{s\}$ is and ideal in that fence.  Also, the vertex restrictions hold as before. So $f$ is well defined.  

The definition of $f$ shows it is clearly cardinality preserving.  To show injectivity, we just need to check the images of $f$ under the two cases cannot be equal.  But this is because $r\not\in f(I)$ in the first case and $r\in f(I)$ in the second.  Finally, $f$ is not surjective since any ideal of $I(\bP)|_{v_R\not\in I, v_L\in I}$ containing both $r$ and $s$ in not in the image.
This completes the proof that the map has the desired properties and of the demonstration of the theorem.
\hqed

\subsection{Fixed sum}

To prove the constant sum $q$-analogue, we will need a $q$-version of the Pell numbers which has also appeared in the work of  Morier-Genoud and Ovsienko~\cite{MGO:qrq}.  
We will use the standard notation
$$
[n]_q = 1 + q + \cdots + q^{n-1}
$$
for $n\ge0$. 
Define the {\em $q$-Pell numbers} by $P_0(q) = 0$, $P_1(q) = q$ and, for $n\ge1$,
\begin{align*}
P_{2n}(q) &=[2]_q P_{2n-1}(q) + q^4 P_{2n-2}(q),\\
P_{2n+1}(q) &=q[2]_q P_{2n}(q) + P_{2n-1}(q).
\end{align*}
For example,
\begin{align*}
P_2(q) & = (1+q)\cdot q + q^4 \cdot 0 = q + q^2,\\
P_3(q) & = (q+q^2) (q+q^2) + q = q + q^2 + 2 q^3 + q^4.
\end{align*}
It is easy to prove by induction that $P_n(q)$ is divisible by $q$
for all $n\ge0$ so that $q^{-1} P_n(q)$ is still a polynomial.

To construct the appropriate suffix, we will need  expressions for the entries in the powers of $A(q)B(q)$.  
\ble
\label{AB^n}
For all $n\ge1$ we have
\beq
\label{AB^n:eqn}
(A(q) B(q))^n 
=
\left(\barr{cc}
(q^2+1-q^{-1}) P_{2n}(q) + q^{-1} P_{2n-1}(q) & P_{2n}(q)\\[5pt]
(q^2 + 1) P_{2n}(q)                        & P_{2n}(q) + q^{-1} P_{2n-1}(q)
\earr\right)
\eeq
\ele
\begin{proof}
 We induct on $n$ where the case $n=1$ is easily verified by direct computation.  Assume the equation for $n$.  Then, applying the induction hypothesis,
\begin{align*}
(A(q) B(q))^{n+1} 
&=A(q) B(q)((A(q) B(q))^n 
\\[10pt]
&\hspace*{-30pt}=
\left(\barr{cc}
q^2[3]_q  & q[2]_q\\[5pt]
q[4]_q    & [3]_q
\earr\right)
\left(\barr{cc}
(q^2+1-q^{-1}) P_{2n}(q) + q^{-1} P_{2n-1}(q) & P_{2n}(q)\\[5pt]
(q^2 + 1) P_{2n}(q)                        & P_{2n}(q) + q^{-1} P_{2n-1}(q)
\earr\right)
\end{align*}

We must now multiply the matrices and verify that each of the entries is the same as the corresponding one in~\eqref{AB^n:eqn} evaluated at $n+1$.  We will just provide the details for the $(1,2)$-entry as the others are similar.

Multiplying the matrices above we see that
\begin{align*}
((A(q) B(q))^{n+1})_{1,2}
&= q^2[3]_q P_{2n}(q) + q[2]_q P_{2n}(q) + [2]_q P_{2n-1}(q)\\[5pt]
& = (q+2q^2+q^3+q^4) P_{2n}(q) + (1+q) P_{2n-1}(q).
\end{align*}
On the other hand, using the recursions for the Pell polynomials, we have
\begin{align*}
P_{2n+2}(q)
&=[2]_q P_{2n+1}(q) + q^4 P_{2n}(q)\\[5pt]
&=q{[2]_q}^2 P_{2n}(q) + [2]_qP_{2n-1}(q) + q^4 P_{2n}(q)\\[5pt]
&=(q+2q^2+q^3+q^4) P_{2n}(q) + (1+q) P_{2n-1}(q).
\end{align*}
So $((A(q) B(q))^{n+1})_{1,2} = P_{2n+2}(q)$ as desired.
\end{proof}

We are now ready to prove our constant sum $q$-result.
\bth
\label{con:sum}
If  $x\ge y\ge 1$ then $\gm_q(x,y)<\gm_q(x+1,y-1)$.
\eth
{\em Proof by matrices.}
We will apply the Suffix Matrix Method in three cases.  We start, as usual, with $\bw=\bc_{x+1,y-1}$.

First suppose that $y=1$ so that $y-1=0$ and $\bw = a^n$.  Write
\begin{align*}
\bw &:= \bu a^2 := \bu \bv\\
\bw'&:= \bu ab := \bu \bv'.
\end{align*}
Clearly $\bw'$ is a path to $(x,y)$.  Furthermore
\begin{align*}
M(q)^\bv &=A(q)^2 = 
\left(\barr{cc}
      q^3 + q^4  &     q + q^2 + q^3\\
   q^2 + q^3 + q^4  & 1 + 2q + q^2 + q^3
\earr\right),\\[10pt]
M(q)^{\bv'} &=A(q) B(q)= 
\left(\barr{cc}
  q^2 + q^3 + q^4    &         q + q^2\\
q + q^2 + q^3 + q^4    &     1 + q + q^2
\earr\right).
\end{align*}
It is easy to see that the elements in the second column of  $M(v)^\bv$ are component-wise larger than the respective elements in the second column of  $M(v)^{\bv'}$.  So the conditions of Step (II) (B) are satisfied and we are done with this case.

For the next case suppose that $y>1$, so that $\bw$ ends in $ab$ by Proposition~\ref{run:pro} (c) and (d). And also assume that the length of the last $a$-run in $\bw$ is at least three.  This proof is similar to that in the first case using
\begin{align*}
\bw &:= \bu aaab := \bu \bv\\
\bw'&:= \bu aabb := \bu \bv'.
\end{align*}
So the details are omitted.

Finally, consider what happens if $\bw$ ends in $ab$ and the last $a$-run has length one or two.  If it is of length two, then we have
$$
\bw := \bu baab = \bu ba(ab)^1
$$
If it is of length one then, by Proposition~\ref{run:pro} (d), all the other runs are of length $1$ or $2$.  And there must be at least one run of length $2$ since otherwise, applying Proposition~\ref{run:pro} (a) and (c), we have $x+1=y-1$ which contradicts $x\ge y$.  So we can write
$$
\bw :=\bu baab ab ab \cdots ab = \bu ba(ab)^n
$$
for some $n\ge2$.

Considering the two possible expressions for $\bw$ in the previous paragraph, we write
\begin{align*}
\bw &:= \bu ba(ab)^n := \bu \bv,\\
\bw'&:= \bu b(ab)^n b := \bu \bv'.
\end{align*}
for some $n\ge1$.
Using the previous lemma gives
\begin{align*}
M(q)^\bv 
\left(\barr{c}
0 \\ 1
\earr\right)
&=\left(\barr{cc}
q^2[3]_q & [4]_q\\[5pt]
q^2[2]_q &  [3]_q
\earr\right)
\left(\barr{c}
 P_{2n}(q)\\[5pt]
 P_{2n}(q) + q^{-1} P_{2n-1}(q)
\earr\right)
\\[10pt]
&= 
\left(\barr{c}
(q^2[3]_q+[4]_q) P_{2n}(q) + q^{-1} [4]_q P_{2n-1}(q)\\[5pt]
(q^2[2]_q+[3]_q) P_{2n}(q) + q^{-1} [3]_q P_{2n-1}(q)
\earr\right)
\end{align*}
while
\begin{align*}
M(q)^{\bv'} 
\left(\barr{c}
0 \\ 1
\earr\right)
&=\left(\barr{cc}
q[2]_q &       1\\[5pt]
 q    &   1
\earr\right)
(A(q) B(q))^n
\left(\barr{c}
1 \\ 1
\earr\right)
\\[10pt]
&= 
\left(\barr{c}
(1+q+3q^2+q^3+q^4) P_{2n}(q) +(q^{-1}+1+q) P_{2n-1}(q)\\[5pt]
(1+2q+q^2+q^3) P_{2n}(q) +(q^{-1}+1) P_{2n-1}(q)
\earr\right).
\end{align*}

To finish this case, we must compare corresponding entries in these two column vectors to show that the hypotheses of Step (II) (B) are satisfied.  We will just provide details for the second row.   So we wish to show $\de(q)>\de'(q)$ or, equivalently $\de(q)-\de'(q)> 0$.  Substituting the values computed, then applying the recursion for $P_{2n}(q)$, and finally the recursion for 
$P_{2n-1}(q)$ gives
\begin{align*}
\de(q)-\de'(q) & =  (q^2[2]_q+[3]_q) P_{2n}(q) + q^{-1} [3]_q P_{2n-1}(q)\\[5pt]
& \hs{50pt} - ((1+2q+q^2+q^3) P_{2n}(q) +(q^{-1}+1) P_{2n-1}(q))\\[5pt]
&= (q^2-q) P_{2n}(q) + q P_{2n-1}(q)\\[5pt]
&= q^3 P_{2n-1}(q) + (q^6 - q^5) P_{2n-2}(q)\\[5pt]
& = (q^6 + q^4) P_{2n-2}(q) + q^3 P_{2n-3}\\[5pt]
& >0.
\end{align*}
This completes the demonstration of the third case and of the theorem.
\hqed

\subsection{Other slopes}

If $L$ is a line in the plane then we let $s(L)$ be its slope.
Consider the {\em lattice point octant}
\beq
\label{oct}
\cO = \{(x,y)\in\bbZ^2 \mid x\ge y\ge 0\}.
\eeq
Let $(x_0,y_0), (x_1,y_1),\ldots$ be the points of $L\cap \cO$ in lexicographic order which we denote by $\le_{\lex}$.  We say that $L$ is {\em $q$-Markov increasing} if 
$$
\gm_q(x_0,y_0)<\gm_q(x_1,y_1) <\cdots
$$
and we similarly apply other adjectives for sequences to lines.   If we say a line is just {\em Markov increasing} we mean that the Markov numbers increase along the line, that is, the $q=1$ case.
Note that when we use the term ``increasing" we always mean strictly increasing and similarly for decreasing.
The theorems of the last three sections can be restated as saying that if $s(L)=0$, $\infty$, or $-1$ then $L$ is $q$-Markov increasing
We can  produce even more such lines.
\bth
\label{s(L)>-1}
If $L$ is a line with $s(L)\ge -1$ then $L$ is $q$-Markov increasing.
\eth
\begin{proof}
We have already noted that this is true if $s(L)=0$, $\infty$, or $-1$.
Take $(x,y),(x',y')\in L\cap\cO$ with 
$(x,y)<_{\lex} (x',y')$. 

First suppose that $0<s(L)<\infty$. Since $L$ does not have infinite slope, we must have $x<x'$. And since the slope of $L$ is positive, $y<y'$.  Now using what we know about slopes $0$ and infinity we have
$$
\gm_q(x,y)<\gm_q(x',y)<\gm_q(x',y').
$$
So the lines in this case are increasing.

We now consider what happens when $-1<s(L)<0$.  The slope restrictions implies that $x<x'$, $y>y'$,
and  $x+y< x'+y'$.
Consider the point $(x+y-y',y')$.  Then the previous inequalities ensure that
$(x,y)<_{\lex} (x+ y-y',y') <_{\lex} (x',y')$.
Furthermore, the line through $(x,y)$ and $(x+ y-y',y')$ has slope $-1$, while the one through $(x+ y-y',y')$ and $(x',y')$ has slope $0$.  Appealing again to our previous results we have
$$
\gm_q(x,y)< \gm_q(x+ y-y',y') < \gm_q(x',y').
$$
This finishes the second case and completes the proof of the theorem.
\end{proof}

\section{Comments, questions, and conjectures}

\subsection{Comparison with the Labb\'e-Lapointe model}
\label{com}

In~\cite{LL:qmi}, Labb\'e and Lapointe proposed a $q$-analogue of the Markov numbers $m_{y/x}$ where $\gcd(x,y)=1$.  We will show that their construction can be generalized to all $x\ge y\ge 0$.  And the resulting polynomials are just the ones we have been considering divided by $q$.

To state their definition, we will need a different type of lattice path using east steps from $(s,t)$ to $(s+1,t)$ and diagonal steps from $(s,t)$ to $(s+1,t+1)$.  We will denote these steps by $e$ and $g$, respectively, since their east steps are associated with a different matrix from ours and the letter $d$ to stand for diagonal is already taken for a down step in a fence.
As usual, we start our paths at the origin and end at some $(x,y)$.
For example, the path in red in Figure~\ref{fig:w3/5eg} would be denoted
$$
\bv = egegg.
$$
Note that if $\bv$ is such a path to $(x,y)$ then we must have $x\ge y$ since $e$ and $g$ steps have slopes $0$ and $1$, respectively.  Also, there is a map from such paths to $NE$-paths given by replacing $e$ with $a$ and $g$ with $ab$.  Under this substitution, the exmple word just given becomes $\bw$ as in~\eqref{w53}.
The {\em diagonal Christoffel path} to $(x,y)$ for $x\ge y\ge0$ is the path $\bd_{x,y}$ using steps $e$ and $g$ and  satisfying conditions (C1) and (C2) for an (ordinary) Christoffel path.  In our example, $\bv=\bd_{5,3}$.

Labb\'e and Lapointe used the matrices
\begin{align}
\label{E(q)}
E(q) &:=
\left(\barr{cc}
q + q^2  & 1\\
q        & 1
\earr\right)
= D_q U_q,\\[5pt]
\label{G(q)}
G(q) &:=
\left(\barr{cc}
q + 2q^2 + q^3 + q^4    &  1 + q\\
q + q^2                 &  1
\earr\right)
=U_q D_q^2 U_q.
\end{align}
Note the fact that they used the same matrix for their east steps that we are using for our north steps.  Now, given a word $\bv\in\{e,g\}^*$, we let
$M(q)^\bv$ be the matrix obtained by replacing each $e$ and $g$ in $\bv$ by $E(q)$ and $G(q)$, respectively.  Although we have used this notation before when substituting $A(q)$ and $B(q)$, the letters in $\bv$ will make it clear which of the two substitutions is meant.  We can now define the {\em Labb\'e-Lapointe $q$-analogue} of $m_{x,y}$ for $x\ge y\ge 0$ by
$$
\llm_q(x,y) = M(q)^{\bd_{x,y}}_{1,2}.
$$
There is a close relationship between these Markov polynomials and ours.

\begin{figure}
    \centering
\begin{tikzpicture}[scale=1.3]
\draw[dotted] (0,0) grid (5,3);
\draw (0,0)--(5,3);
\draw(2.3,1.7) node{$\ell_{3/5}$};
\draw[thick,red] (0,0)--(1,0)--(2,1)--(3,1)--(4,2)--(5,3);
\draw(.5,-.2) node{$e$};
\draw(1.7,.3) node{$g$};
\draw(2.5,.8) node{$e$};
\draw(3.7,1.3) node{$g$};
\draw(4.7,2.3) node{$g$};
\draw(-.2,-.2) node{$(0,0)$};
\draw(5.2,3.2) node{$(5,3)$};
\end{tikzpicture}
    \caption{Constructing the diagonal Christoffel path $\bc_{5,3}$}
    \label{fig:w3/5eg}
\end{figure}

\bth
\label{LL}
For all $x\ge y \ge 0$ we have
$$
\gm_q(x,y) = q\cdot \llm_q(x,y).
$$
\eth
\begin{proof}
There are three cases depending on whether $y=0$, $x=y$, or $x>y>0$.  Since they are similar, we only do the third.

Let $\bw =\bc_{x,y}$.  Since $x>y>0$  we can write
\beq
\label{wm}
\bw = a^{m_1} b a^{m_2} b \ldots a^{m_k} b
\eeq
for some $m_1,m_2,\ldots,m_k>0$.  Using Lemma~\ref{ABUD} to substitute for $A(q)$ and $B(q)$ in the following product and then rewriting it using~\eqref{DUT} we obtain
\begin{align*}
M(q)^\bw 
&= A(q)^{m_1} B(q) A(q)^{m_2} B(q) \cdots A(q)^{m_k} B(q)\\[5pt]
&= (\tf U_q^2)^{m_1} D_q U_q (\tf U_q^2)^{m_2} D_q U_q \cdots (\tf U_q^2)^{m_k} D_q U_q \\[5pt]
&= \tf U_q (U_q\tf U_q)^{m_1-1} U_q D_q U_q \tf U_q (U_q\tf U_q)^{m_2-1} U_q D_q U_q \tf U_q \cdots (U_q\tf U_q)^{m_k-1} U_q D_q U_q\\[5pt]
&= \tf U_q (D_q U_q)^{m_1-1} U_q D_q^2 U_q (D_q U_q)^{m_2-1} U_q D_q^2 U_q \cdots (D_q U_q)^{m_k-1} U_q D_q U_q\\[5pt]
&= \tf U_q N(q)  U_q
\end{align*}
where $N(q)$ is the product of all the factors except the initial $\tf U_q$ and final $U_q$.  Writing
$$
N(q)= \left(\barr{cc} \al(q) &\be(q) \\ \ga(q) &\de(q) \earr\right)
$$
we see that
\begin{align*}
\gm_q(x,y)
&= M(q)^\bw_{1,2}\\[5pt]
&= (\tf U_q N(q)  U_q)_{1,2}\\[5pt]
&=\left[
\left(\barr{cc}
q&0\\
q&1
\earr\right)
\left(\barr{cc} \al(q) &\be(q) \\ \ga(q) &\de(q) \earr\right)
\left(\barr{cc}
q&1\\
0&1
\earr\right)
\right]_{1,2}
\\[5pt]
& = q (\al(q) + \be(q)).
\end{align*}

On the other hand, using the notation of~\eqref{wm}, we see that the diagonal Christoffel word $\bv=\bd_{x,y}$ has the form
$$
\bv= e^{m_1-1} g e^{m_2-1} g \ldots e^{m_k-1} g.
$$
So
\begin{align*}
M(q)^\bv &= (D_q U_q)^{m_1-1} U_q D_q^2 U_q (D_q U_q)^{m_2-1} U_q D_q^2 U_q \cdots (D_q U_q)^{m_k-1} U_q D_q^2 U_q\\[5pt]
&= N(q) D_q U_q
\end{align*}
where $N(q)$ is as in the previous paragraph.  Now
\begin{align*}
\llm_q(x,y)
&= M(q)^\bv_{1,2}\\[5pt]
&= (N(q) D_q  U_q)_{1,2}\\[5pt]
&=\left[
\left(\barr{cc} \al(q) &\be(q) \\ \ga(q) &\de(q) \earr\right)
\left(\barr{cc}
q+q^2&1\\
q&1
\earr\right)
\right]_{1,2}
\\[5pt]
& = \al(q) + \be(q).
\end{align*}
Comparing this with the final line of the previous paragraph completes the proof.
\end{proof}

Another $q$-analogue with symmetric coefficients was studied in \cite{kog:qtm,LM:qmg,O:op,EJMO:qmn}.  The various versions are the same up to multiplication by a power of $q$. 
\subsection{Symmetry}
\label{sym}

In this subsection we will show that there is a close relationship between that Markov polynomials $\gm_q(x,y)$ and $\gm_q(y,x)$.  Essentially, one can be derived from the other by reading the coefficients backwards. This will permit us to do the case of $x=0$ left open in Theorem~\ref{alxy:thm}.

Given $\bw\in\{a,b\}^*$ we define
$$
\bwt = \text{ the word obtained by reading $\bw$ backwards and exchanging $a$'s and $b$'s.}
$$
For example, if $\bw = abbaaabb$ then $\bwt=aabbbaab$.  Our interest in $\bwt$ stems from the following result which is well-known in the case $\gcd(x,y)=1$, but we provide a proof for all $(x,y)\in\bbN^2$.
\ble
\label{bct}
For $(x,y)\in\bbN^2$ we have
$$
\bct_{x,y} = \bc_{y,x}
$$
\ele
\begin{proof}
Take the line segment $\ell_{x,y}$ and the path $\bc_{x,y}$ and reflect them about the line $y=x$.  The result will be $\ell_{y,x}$ together with a path weakly above this line segment which encloses no interior lattice points.  This corresponds to interchanging $a$'s and $b$'s in $\bc_{x,y}$.  Now rotate the path obtained by $180^o$ so that now lies below $\ell_{y,x}$ and is, in fact, the path $\bc_{y,x}$.  This corresponds to reversing the previous word and finishes the proof.
\end{proof}

We can now prove the main result of this subsection
\bth
\label{wt:thm}
Suppose $\bw\in\{a,b\}^*$ and that
$$
M(q)^\bw = 
 \left(\barr{cc} \al(q) &\be(q) \\[5pt] \ga(q) &\de(q) \earr\right).
$$
Then
$$
M(q)^{\bwt} = 
\left(\barr{cc} q^{2|\bw|}\ \de(1/q) & q^{2|\bw|-1}\ \be(1/q) \\[5pt] 
q^{2|\bw|+1}\ \ga(1/q) & q^{2|\bw|}\ \al(1/q) \earr\right).
$$
In particular, for all $(x,y)\in\bbN^2$ we have
$$
\gm_q(y,x) = q^{2x+2y-1} \gm_{1/q}(x,y).
$$
\eth
\begin{proof}
Clearly the second assertion follows from the first, the previous lemma, and the fact that $|\bc_{x,y}|=x+y$.  The matrix equality is proved by induction on $|\bw|$, where the case $|\bw|=0$ is easy to check.  There are two similar cases depending on whether $w$ ends in $a$ or $b$.  So, we will just present details of the former.

Write $\bw = \bv a$ where
$$
M(q)^\bv = 
 \left(\barr{cc} \ka(q) &\la(q) \\[5pt] \mu(q) &\nu(q) \earr\right).
$$
It follows that the matrix for  is
\begin{align*}
M(q)^\bw 
& =\left(\barr{cc} \al(q) &\be(q) \\[5pt] \ga(q) &\de(q) \earr\right)\\[10pt]
&= \left(\barr{cc} \ka(q) &\la(q) \\[5pt] \mu(q) &\nu(q) \earr\right)
 \cdot \left(\barr{cc} q^2 & q \\[5pt] q^2 & 1+q \earr\right)\\[10pt]
 &=  \left(\barr{cc} 
 q^2\ \ka(q) + q^2\ \la(q) & q\ \ka(q) + (1+q)\ \la(q)
 \\[5pt] 
 q^2\ \mu(q) + q^2\ \nu(q)  & q\ \mu(q) + (1+q)\ \nu(q)
 \earr\right).
\end{align*}

On the other hand, $\bwt=b\tilde{\bv}$.  Using this equality and induction gives
\begin{align*}
M(q)^{\bwt} 
&= 
\left(\barr{cc} q+q^2 & 1 \\[5pt] q & 1 \earr\right) \cdot
\left(\barr{cc} q^{2|\bv|}\ \nu(1/q) & q^{2|\bv|-1}\ \la(1/q) \\[5pt] 
q^{2|\bv|+1}\ \mu(1/q) & q^{2|\bv|}\ \ka(1/q) \earr\right)
 \\[10pt]
 &= 
 \left(\barr{cc} q^{2|\bv|}(q + q^2)\ \nu(1/q) + q^{2|\bv|+1}\ \mu(1/q)
 &  q^{2|\bv|}(1 + q)\ \la(1/q) + q^{2|\bv|}\ \ka(1/q) 
 \\[5pt] 
q^{2|\bv|+1} \nu(1/q) + q^{2|\bv|+1}\ \mu(1/q)
 &  q^{2|\bv|}\ \la(1/q) + q^{2|\bv|}\ \ka(1/q) \earr\right).
\end{align*}

We now confirm that the $(2,2)$-entry of $M(q)^{\bwt}$ is what we wish it to be.  But using the equalities for $M(q)^\bw$ we have
$$
q^{2|\bw|} \al(1/q) = q^{2|\bw|}\ q^{-2}\ \ka(1/q) + q^{2|\bw|}\ q^{-2}\ \la(1/q)
= q^{2|\bv|}\ \la(1/q) + q^{2|\bv|}\ \ka(1/q).
$$
Since this agrees with the computation for $M(q)^{\bwt}$, we have confirmed this entry.  The others are done similarly, and the reader can easily supply the details.
\end{proof}

We wish to use the previous theorem to finish the case not covered by Theorem~\ref{alxy:thm}.  To do so, 
suppose that $f(q)$ is a polynomial in $q$ of degree $d\ge0$ and write
$$
f(q) = a_0 + a_1 q + \cdots+ a_{d-1} q^{d-1} +  a_d q^d.
$$
Now
$$
q^d f(1/q) = a_d + a_{d-1} q +\cdots + a_1 q^{d-1} + a_0 q^d.
$$
So, the coefficient sequence $(a_0,a_1,\ldots,a_d)$ is reversed when passing from $f(q)$ to $q^d f(1/q)$.  

On the poset side, the {\em dual} of a poset $P$ is the poset $P^*$ with the same elements and partial order $x\le y$ in $P^*$ if and only if $y\le x$ in $P$.  So, the map $I\mapsto (P\setm I)^*$ is a bijection from the ideals
of $P$ of size $k$ to the ideals of $P^*$ of size $|P|-k$.  Thus we have
\beq
\label{dual}
\fri(P^*,q) = q^{|P|} \fri(P,1/q).
\eeq
Our interest in duals comes from the following result,
\bpr
\label{iso:pro}
For all $(x,y)\in\bbN^2$ with $(x,y)\neq(0,0)$ we have a poset isomorphism
$$
\cF_{x,y} \iso \cF_{y,x}^*.
$$
\epr
\begin{proof}
Since $(P^*)^*\iso P$, we can assume $x\ge y\ge 0$.  As in the proof of Theorem~\ref{LL}, we have three similar cases depending on whether $y=0$, $y=x$, or $x>y>0$. We will just focus on the third.

Let $\bw=\bc_{x,y}$.  Since $x>y>0$ we have that $\bw$ starts with $aa$ and ends with $ab$.  So, by Definition~\ref{alw}, we have 
$\al_\bw=(1,1,a_1,\ldots,a_n,2,1)$ for some $a_1,\ldots,a_n\in\{1,2\}$.
Since $\bw$ begins with $a$ and ends with $b$ we have, from Lemma~\ref{ud:lem} that $\cF(\bw)$ ends with a down step.
Appealing to Definition~\ref{alxy:def}, we have
$$
\al_{x,y}= (0,1,a_1,\ldots,a_n,1,0)
$$
so that $\cF_{x,y}$ begins with a down step and ends with an up step.

From Lemma~\ref{bct} we have that $\bc_{y,x}=\bwt$.  Since the algorithm in 
Definition~\ref{alw} only depends on whether adjacent elements are equal or not, the definition of the tilde operation implies 
$\al_{\bwt}=(2,a_n,\ldots,a_1,1,1,1)$
where the $a_i$ are as in the previous paragraph.  So, 
$$
\al_{y,x} = (1,a_n,\ldots,a_1,1,0,0)
$$ 
and $\cF_{y,x}$ begins with an up step and ends with a down step.
Comparing the expressions for  $\al_{x,y}$ and $\al_{y,x}$ and taking into account beginning and ending steps of both, we see that
$\cF_{x,y}$ can be obtained from $\cF_{y,x}$ by a $180^\circ$ rotation.
Since such a rotation inverts the partial order, we are done.
\end{proof}

We now have everything in place to do the remaining case from Theorem~\ref{alxy:thm}.
\bco
\label{x=0}
If $(0,y)\in\bbN^2$ with $y\neq 0$ then
$$
\gm_q(0,y) = \fri(\cF_{0,y}).
$$
\eco
\begin{proof}
We have $\bc_{0,y}=b^y$.  
Applying Definition~\ref{alw} and Definition~\ref{alxy:def}
gives
$$
\al_{0,y}=(0,1^{2y-3},0).
$$
So, using the previous proposition,
both $\cF_{0,y}$ and $\cF_{y,0}$ have $2y-2$ vertices.
Now applying Theorem~\ref{wt:thm}, Theorem~\ref{alxy:thm}, Equation~\eqref{dual}, and Proposition~\ref{iso:pro} in turn gives
\begin{align*}
  \gm_q(0,y)
  &= q^{2y-1} \gm_{1/q}(y,0)\\[5pt]
  & = q^{2y-1} \cdot q^{-1}\ \fri(\cF_{y,0},q^{-1})\\[5pt]
  & = q^{2y-2}\cdot \fri(\cF_{y,0},q^{-1})\\[5pt]
  & =\fri(\cF_{y,0}^*,q)\\[5pt]
   & =\fri(\cF_{0,y},q)
\end{align*}
as desired.
\end{proof}

\subsection{Relationship with the Uniqueness Conjecture}

In this section we will discuss various connections between monotonicity and uniqueness.  We will first prove a uniqueness result for our $q$-grid Markov numbers.  This will extend and simplify work of Labb\'e, Lapointe, and Steiner~\cite{LLS:qmi}.  We will also consider extending a $q=1$ monotonicity theorem of Huang~\cite{hua:mgm}.  

To prove uniqueness of the $\gm_q(x,y)$, we will use the following notation.
If $f(q)$ is a polynomial in $q$ then $\deg f(q)$ will be its degree.   And if  $k\in\bbN$ then we let
$$
[q^k]f(q) = \text{ the coefficient of $q^k$ in $f(q)$}.
$$
Recall the octant $\cO$ as defined by~\eqref{oct}.
The following lemma will be useful.
\ble
\label{d:lem}
Suppose $(x,y)\in\cO$ with  $(x,y)\neq(0,0)$.
Let $d = \deg\fri(\cF_{x,y})$.  Then
$$
d = \begin{cases}
2x - 2 & \text{if $y=0$,}\\
2x+2y - 3 &\text{else,}
\end{cases}
$$
and
$$
[q^{d-1}] \fri(\cF_{x,y}) = \begin{cases}
x-1 & \text{if $y=0$,}\\
x &\text{else.}
\end{cases}
$$
\ele
\begin{proof}
There are three cases depending on whether $y=0$, $y=x$, or $x>y>0$.  As usual, we only provide details for the third possibility.

Let $\bw=\bc_{x,y}$.  Applying Proposition~\ref{run:pro} (c) and (d) as well as the assumption $x> y>0$, we can write
$$
\bw = a^{m_1} b a^{m_2} b \ldots a^{m_y} b
$$
where $m_1\ge2$ and $m_2,\ldots,m_y\ge1$ and $\sum_i m_i = x$. So, the total number of $aa$ pairs in $\bw$ is $\sum_i (m_i-1) = x - y$ while that number of adjacent unequal pairs is $2y-1$.  From Definition~\ref{alw} it follows that
$\al_\bw$ is a composition of 
$$
|\al| = 2(x-y) + 1 + 2(2y-1) = 2x + 2y -1.
$$
Now, from Definition~\ref{alxy:def} we see that $|\al_{x,y}|= 2x+2y-4$.
It follows that the number of vertices of $\cF_{x,y}$, which is also the degree of $\fri(\cF_{x,y})$, is $d=|\al_{x,y}|+1= 2x+2y-3$ which agrees with the statement of the lemma.

As far as the coefficient of $q^{d-1}$, this is just the number of maximal elements of $\cF_{x,y}$.  It follows from the previous paragraph, as well as the fact that $\bw$ starts with $aa$ and ends with $ab$, that
$$
\al_{x,y} = (0, 1^{2m_1-3}, 2^2, 1^{2m_2-2}, 2^2,\ldots 
 1^{2m_{y-1}-2}, 2^2, 1^{2m_y-1},0).
$$
From this expression we see that  $\cF_{x,y}$ begins with a down step because of the initial $0$ in $\al_{x,y}$.  And the number of nonzero parts in $\al_{x,y}$ is even, so that $\cF_{x,y}$ ends with an up step.  The structure of such a fence implies that the number of maximal elements is
$$
1 + \ell(\al_{x,y})/2 = 1 + \frac{\sum_i (2m_i) - 2}{2}=\sum_i m_i = x
$$
as desired.
\end{proof}

In~\cite{LLS:qmi}, Labb\'e, Lapointe, and Steiner give a uniqueness proof for the Labb\'e-Lapointe $q$-analogue of $m_{y/x}$ discussed in Subsection~\ref{com}.  By Theorem~\ref{LL}, the next result generalizes theirs to the grid case and has a simpler proof.  
\bth
\label{mmq:uni}
If $(x,y),(s,t)\in\cO$ with $(x,y)\neq(s,t)$ then
$$
\gm_q(x,y) \neq \gm_q(s,t).
$$
\eth
\begin{proof}
It suffices to show that, if we are given a polynomial $f(q)$ which equals $\gm_q(x,y)$ for some $(x,y)\in\cO$, then we can determine $x$ and $y$ from $f(q)$. From Theorem~\ref{alxy:thm} and Corollary~\ref{x=0} we know that 
$f(q)= q\ g(q)$ for some polynomial $g(q)$ which is $\fri(\cF_{x,y})$ for some $(x,y)\in\cO$.  So, we are reduced to determining $(x,y)$ from $g(q)$.  

Let $d=\deg g(q)$.
It follows from the previous lemma that $\deg\fri(\cF_{x,y})$ is even if and only if $y=0$.  So $g(y)$ determines whether $y=0$ or not.  If $y=0$ then, using Lemma~\ref{d:lem} again, $x = (d+2)/2$ and so we are done in this case.

If $y>0$ then, using using the lemma once again, $x=[q^{d-1}] g(q)$.  And once $x$ is known we have $y=(d+3)/2 - x$.  Again, we have determined both coordinates are so $g(y)$ is unique.
\end{proof}

If $f(q)<g(q)$ component-wise then $f(1) < g(1)$.  So, as a corollary of Theorem~\ref{s(L)>-1}, any two grid Markov numbers connected by a line $L$ of slope $s(L)>-1$ must be distinct since $L$ is increasing.  An even stronger theeorem can be proved in the $q=1$ case.    To state this result, we will need the following definitions and notation.  A real number sequence $a_0,a_1,\ldots$ is {\em unimodal} if there is an index $k$ such that
$$
a_0 \le a_1 \le \ldots \le a_k \ge a_{k+1} \ge \ldots.
$$
Such sequences abound in combinatorics, algebra, and geometry.
Call the sequence {\em co-unimoodal} if there is a $k$ with
$$
a_0\ge a_1 \ge \ldots \ge a_k \le a_{k+1} \le \ldots.
$$
Call a co-unimodal sequence {\em strict} if all the inequalities are strict, and {\em nontrivial} if it is strict and both the decreasing and increasing portions are nonempty.  We also let
$$
\si_{-} = -\frac{\ln(3/2+\sqrt{5}/2)}{\ln(3/2+3\sqrt{5}/10)}\approx -1.2417,
$$
and
$$
\si_+ = -\frac{\ln(3/2+3\sqrt{2}/4)}{\ln(4/3+2\sqrt{2}/3)}\approx -1.1432.
$$
The following theorem was conjectured by Lee, Li, Rabideau, and Schiffler~\cite{LLRS:omn}
and  proved by Gaster~\cite{gas:bsm} for ordinary Markov numbers.  Then Huang~\cite{hua:mgm} proved it for grid Markov numbers
\bth[\cite{hua:mgm}]
\label{hua}
Let $L$ be a line of rational slope $s(L)$.
\ben
\item[(a)]  If $s(L)> \si_+$ then $L$ is Markov increasing.
\item[(b)]  If $s(L) < \si_-$ then $L$ is Markov decreasing.
\item[(c)]  If $\si_ < s(L) < \si_+$ then almost every such line is nontrivial co-unimodal.\hqed
\een
\eth

Unfortunately, a $q$-analogue of this theorem cannot hold for the $q$-grid Markov numbers we have been considering.  For example, consider the points
$(11,10)$ and $(19,1)$ as well as the line $L$ through them.  Then
$s(L)=-9/8>\si_+$.  So, we are in case (a) above and $m_{11,10}<m_{19,1}$.
But $\gm_q(11,10)$ has $38$ nonzero terms while $\gm_q(19,1)$ only has $36$.  So it is impossible to have $\gm_q(11,10)<\gm_q(19,1)$ component-wise.  This raises the following question.
\begin{question}
Is there an interesting $q$-analogue of the grid Markov numbers which will provide a full $q$-extension of Theorem~\ref{hua} to all lines $L$?
\end{question}

\subsection{Other questions}

The reader will have noticed that we did not give a fence proof of the constant sum result.
\begin{question}
Is there a way to prove Theorem~\ref{con:sum} using ideal polynoials of fences?
\end{question}

Given a polynomial with real coefficients, $f(q)$, one could as what properties its coefficient sequence has.  As with lines, we will apply sequence adjectives to polynomials in this way.  The following result was conjectured by Morier-Genoud and Ovsienko~\cite{MGO:qrq}.  Progress was made by McConville, Sagan, and Smyth~\cite{MSS:ruc}, and then proved in full by Kantarc\i~O\u{g}uz and Ravichandran~\cite{OR:rpf} using circular fences
\bth[\cite{OR:rpf}]
For all $(x,y)\in\cO$ we have that $\gm_q(x,y)$ is unimodal.\hqed
\eth

There are stronger properties which imply unimodality.  Say that  a real-number sequence $a_0,\ldots,a_n$ is {\em log-concave} if
$$
a_k^2 \ge a_{k-1} a_{k+1}
$$
for all $0<k<n$.  It is well known that if a sequence is log-concave and positive then it is unimodal.  Unfortunately, our polynomials are not always log-concave as witness $\gm_q(2,1)=q+q^2+2q^3+q^4$.  However, some of them are such as
$$
\gm_q(4,2) = q + 3q^2 + 7q^3 + 11q^4 + 14q^5 + 14q^6 + 12q^7 + 8q^8 + 4q^9 + q^{10}.
$$
This raises the following question.
\begin{question}
Under what circumstances is $\gm_q(x,y)$ log-concave?
\end{question}

We hope that the reader will work on the various conjectures and questions we have raised.

\nocite{*}
\bibliographystyle{alpha}

\end{document}